\documentclass[12pt,letterpaper,onecolumn]{amsart}

\calclayout

\allowdisplaybreaks

\usepackage[isbn=false, maxbibnames=10]{biblatex}
\usepackage{xurl}

\AtBeginBibliography{\raggedright}
\usepackage{amsmath}
\usepackage{amssymb}
\usepackage{amsthm}
\usepackage{graphicx}
\usepackage{subcaption}
\usepackage{mathrsfs}
\usepackage{tikz-cd}
\usepackage{hyperref}
\usepackage{mathtools}
\usepackage[shortlabels]{enumitem}
\usepackage[foot]{amsaddr}
\newcommand{\Var}{\mathrm{Var}}
\newcommand{\Hom}{\mathrm{Hom}}

\DeclareMathOperator{\rank}{\mathrm{rank}}

\newcommand{\inv}{\mathrm{inv}}

\newcommand{\mcL}{\mathcal{L}}

\newcommand{\R}{\mathbb{R}}

\newcommand{\C}{\mathbb{C}}
\newcommand{\E}{\mathbb{E}}
\newcommand{\F}{\mathbb{F}}
\newcommand{\N}{\mathbb{N}}

\newcommand{\ff}[2]{{#1}^{\underline{#2}}}

\newcommand{\ve}{\varepsilon}

\newcommand{\parens}[1]{\left( #1 \right)}
\newcommand{\norm}[1]{\lVert #1 \rVert}

\newcommand{\binomq}{\genfrac{[}{]}{0pt}{}}

\tikzset{tail reversed/.code={\pgfsetarrowsstart{tikzcd to}}}

\newtheorem{theorem}{Theorem}[section]
\newtheorem*{theorem*}{Theorem}
\newtheorem*{proposition*}{Proposition}
\newtheorem{corollary}[theorem]{Corollary}

\newtheorem*{observation*}{Observation}
\theoremstyle{definition}
\newtheorem{proposition}[theorem]{Proposition}

\newtheorem{lemma}[theorem]{Lemma}

\newtheorem*{definition*}{Definition}
\newtheorem{example}[theorem]{Example}

\newtheorem{remark}[theorem]{Remark}

\title{Probabilizing the Rook Monoid}
\author{Persi Diaconis}
\address[PD]{Departments of Mathematics and Statistics, Stanford University}
\author{Aram Lindroth}
\address[AL]{Department of Mathematics, Stanford University}

\begin{document}
\begin{abstract}
The rook monoid $R_n$ (symmetric inverse semigroup) is the set of $n\times n$ binary matrices with no two ones in the same row or column. It arises in basic tasks such as Gaussian elimination and has generated a healthy literature in the combinatorics, algebra and semigroup communities. We ask: Pick $\sigma\in R_n$ uniformly at random. What does $\sigma$ ``look like?" For example, what is the rank of a typical $\sigma$? How many descents and inversions are there? What is the distribution of the length function? There is a unique decomposition of $\sigma$ into disjoint paths and cycles. How many cycles and paths are there, and how long are they? We give limit theorems for these and other questions. 
\end{abstract}

\maketitle

\section{Introduction}

The rook monoid $R_n$ (symmetric inverse semigroup) may be described as the set of $n\times n$ binary matrices with at most one $1$ in each row and column.

\begin{example}
For $n=2$, 
$$
R_2 = \left\{
\begin{pmatrix}0&0\\0&0\end{pmatrix},
\begin{pmatrix}0&1\\0&0\end{pmatrix},
\begin{pmatrix}0&0\\0&1\end{pmatrix},
\begin{pmatrix}0&0\\1&0\end{pmatrix},
\begin{pmatrix}1&0\\0&0\end{pmatrix},
\begin{pmatrix}0&1\\1&0\end{pmatrix},
\begin{pmatrix}1&0\\0&1\end{pmatrix}
\right\},
$$
so $|R_2|=7$. 
\end{example}

It is easy to see that
\begin{equation}
\label{eqn:rookcard}
    |R_n| = \sum_{k=0}^n \binom{n}{k}^2 k!.
\end{equation}
This is sequence A002720 in OEIS; the first few values are
$$
\begin{array}{c|rrrrrr}
    n & 1 & 2 & 3 & 4 & 5 & 6 \\
    \hline
     |R_n| & 2 & 7 & 34 & 209 & 1546 & 13327
\end{array}
$$
and standard asymptotics (see \cite{lifschitz-pittel} for a ``manual" argument, or \cite{bassino-nicaud-weil} for a proof via the saddle-point method) show
\begin{equation}
\label{eqn:cardinality-asymptotic}
    |R_n| \sim \frac{c n! e^{2\sqrt{n}}}{n^{1/4}},
    \qquad c = \frac{1}{2\sqrt{e\pi}}.
\end{equation}
These quantities appear in a surprisingly wide variety of situations, some of which we review in Section \ref{sec:notation-literature}.

This paper investigates a basic question: ``What does a typical $\sigma\in R_n$ `look like'?'' This is, of course, not a formal mathematical question, but it is easy to make precise in a wide variety of natural ways.

For example, for $\sigma_n\in R_n$, write $|\sigma_n|$ for the rank of $\sigma_n$ (the number of ones). What is the distribution of $|\sigma_n|$ for $\sigma_n\in R_n$ uniform? Letting $r_{nk}=\binom{n}{k}^2 k!$ be the number of $\sigma_n\in R_n$ of rank $k$, the generating polynomial $\sum_{k=0}^n r_{n,k}t^k$ has only real roots, as described in Section \ref{sec:rank-distribution}. Using this, we prove a central limit theorem for $|\sigma_n|$:

\begin{theorem}
\label{thm:rank}
    For $\sigma_n\in R_n$ uniformly chosen, as $n\to\infty$,
    $$
    \frac{|\sigma_n|-(n-\sqrt{n})}{n^{1/4}/\sqrt{2}}\Rightarrow N(0,1).
    $$
\end{theorem}

\begin{figure}
    \centering
    \includegraphics[width=1\linewidth]{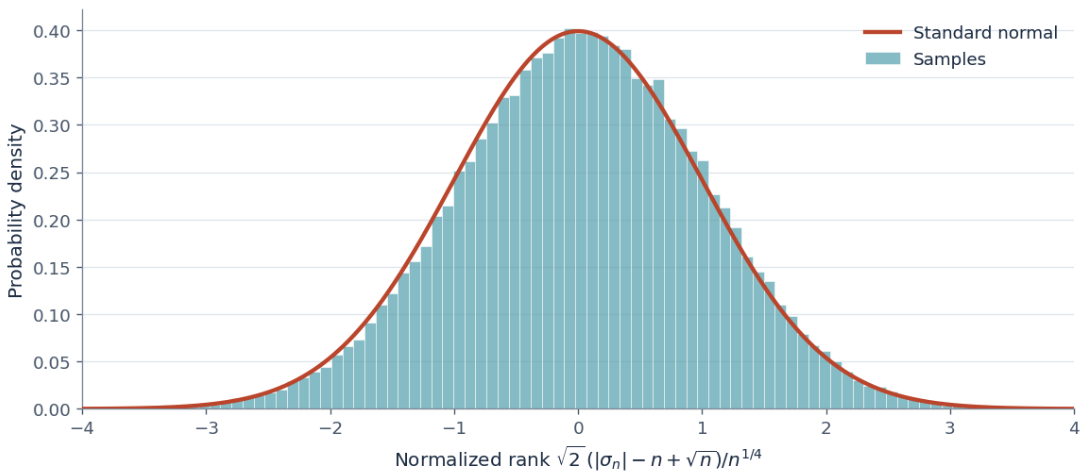}
    \caption{Scaled rank of 100,000 uniformly sampled elements of $R_{1000000}$ (blue) vs. the standard normal limit (red).}
    \label{fig:rank}
\end{figure}

\noindent Theorem \ref{thm:rank} is proved in Section \ref{sec:rank-distribution} with a non-asymptotic Berry--Esseen error bound, and again in Section \ref{subsec:permutation-completion} by transferring a limit theorem for cycles from $S_n$. This convergence is illustrated in Figure \ref{fig:rank}.

For another example, note that the symmetric group $S_n$ acts on $R_n$ by conjugation. As described in Section \ref{subsec:various-notations}, the orbits are described by a decomposition of elements of $R_n$ into disjoint ``paths and cycles," mirroring the cycle decomposition of permutations.
Let $a_i(\sigma_n)$ be the number of paths of length $i$ in $\sigma_n\in R_n$ and $b_j(\sigma_n)$ be the number of cycles of length $j$ in $\sigma_n$, for $1\leq i,j\leq n$. Mirroring classical results for the symmetric group, random $\sigma_n$ have $a_i,b_j$ with approximately independent Poisson distributions:

\begin{theorem}
\label{thm:poisson}
    Fix $k$ and let $A_1,\dots,A_k$, $B_1,\dots,B_k$ be fixed subsets of $\N$. Then, for $\sigma_n\in R_n$ uniformly chosen,
    $$
    \begin{aligned}
    &\Pr\{a_1(\sigma_n)\in A_1,\dots,a_k(\sigma_n)\in A_k,
    b_1(\sigma_n)\in B_1,\dots,b_k(\sigma_n)\in B_k\} \\
    &\qquad\to \prod_{i=1}^k \mathrm{Pois}_1(A_i)
    \prod_{j=1}^k \mathrm{Pois}_{1/j}(B_j),
    \end{aligned}
    $$
    as $n\to\infty$, where $\mathrm{Pois}_\theta(\ell)=e^{-\theta}\theta^\ell/\ell!$ is the measure with mean $\theta$.
\end{theorem}

\noindent Theorem \ref{thm:poisson} is proved in Section \ref{sec:paths-cycles}, which explains paths and cycles and gives an exact analog of P\'olya's cycle index. 

Theorem \ref{thm:poisson} works well for short paths and cycles. As for $S_n$, the distribution of the large lengths is more difficult, and is handled using a transfer theory developed in Section \ref{sec:transfer}. In particular, we show that the length $L(\sigma_n)$ of the largest cycle satisfies
\begin{theorem}
    For $\sigma_n\in R_n$ uniform, 
    $$
    \frac{L(\sigma_n)}{\sqrt{n}}\Rightarrow WD,
    $$
    where $W$ and $D$ are independent random variables with $\mathrm{Exp}_1$ and Dickman distributions, respectively. (See Section \ref{subsec:permutation-part} for a definition of $D$.)
\end{theorem}
 
 For long paths, the same transfer technique shows

\begin{theorem}
\label{thm:longest-path}
    For $\sigma_n\in R_n$ uniformly chosen, let $L^*(\sigma_n)$ be the length of the longest path in $\sigma_n$. Then
    $$
    \frac{L^*(\sigma_n) - \frac{1}{2}\sqrt{n}\log n}{\sqrt{n}}\Rightarrow G,
    $$
    where $G$ is a standard Gumbel distribution.
\end{theorem}

\noindent In fact, the transfer technique characterizes the joint limiting distribution for the lengths of the $k$ longest paths, and likewise for the $k$ longest cycles, for each fixed $k$. The transfer theorem is also used in Section \ref{sec:transfer} to prove limit theorems for a variety of other features of partial permutations $\sigma_n\in R_n$, including for descents, inversions, and cycle and path counts. 

In rough terms, our results say that a ``typical" element of $R_n$ has about $\frac{1}{2}\log n$ cycles and $\sqrt{n}$ paths. The cycles involve on the order of $\sqrt{n}$ labels, meanwhile paths occupy the remainder. Conditional on the event that the cycles involve $k$ labels, the product of the cycles looks like a uniform permutation from $S_k$; meanwhile, the set of paths looks like the set of cycles of an element $\pi$ of $S_{n-k}$ chosen with probability proportional to $\prod_{C\text{ a cycle of }\pi} |C|$, with each cycle ``broken" at a uniformly random point to form a path. This type of measure on permutations has a healthy literature (see \cite[Section 2.4.5]{diaconis-ram}, as well as \cite{zeindler,maples-nikeghbali-zeindler}).

One final main result concerns the length function $\ell(\sigma)$ of Louis Solomon \cite{solomon-length}, which arises naturally when studying the Bruhat decomposition
$$
\mathrm{Mat}_n(\F_q) = \coprod_{\sigma\in R_n} B\sigma B,
$$
where $B$ is the Borel subgroup of upper triangular matrices in $\mathrm{GL}_n(\F_q)$. It extends the length function based on inversions if $\sigma\in S_n$. Careful definitions are in Section \ref{sec:length-distribution}. We prove

\begin{theorem}
\label{thm:length}
    For $\sigma_n$ uniformly chosen in $R_n$, if $n$ is large,
    $$
    \frac{\ell(\sigma_n)-n^2/4}{n^{3/2}/6}\Rightarrow N(3,1).
    $$
\end{theorem}

\noindent The argument exploits remarkable generating functions of Louis Solomon \cite[Theorem 2.45]{solomon-length}
for $\sigma_n\in R_n$ of rank $r$ and then a transfer theory allowing us to pass from fixed $r$ to random $r$ using Theorem \ref{thm:rank}.

\begin{remark}
    We hope this paper will interest combinatorialists, probabilists, algebraists and semigroup theorists. Since these subjects have small intersection, we have tried to write with full details and definitions.
\end{remark}

Section \ref{sec:notation-literature} reviews both the large literature on the rook monoid and the many representations of elements $\sigma_n\in R_n$. Section \ref{sec:rank-distribution} presents the connection to Laguerre polynomials (used crucially to prove Theorem \ref{thm:rank}). Section \ref{sec:paths-cycles} examines a useful path-cycle generating function in the spirit of Pólya theory and uses this to prove the limiting Poisson approximation of Theorem \ref{thm:poisson}. Section \ref{sec:transfer} proves an elementary transfer theorem and uses it to prove a wide variety of limit theorems for features of rook monoid elements. Section \ref{sec:length-distribution} proves the central limit approximation of Theorem \ref{thm:length}. 

\noindent\textbf{Acknowledgments.} We are grateful to João Araújo, Mahir
Can, Sourav Chatterjee, Susan Holmes, Stuart Margolis, John Meakin, Arun Ram, Richard Stanley, and Ben Steinberg for valuable discussions, comments, corrections, and suggestions. We thank Ben Steinberg for bringing to our attention the applications of partial permutations discussed in Section \ref{subsec:geo-grp}, and João Araújo for bringing to our attention the prior work on the combinatorics of $R_n$ in \cite{ganyushkin-mazorchuk}.

\noindent\textbf{AI Statement.} The contributions of generative AI to this paper are as follows. (1) The proof of Proposition \ref{prop:rank-mean-variance} was produced by ChatGPT after several rounds of prompting in search of a short and elementary proof of the already well-known asymptotic mean and variance of the rank. (2) After we recognized the relevance of the measures on $S_n$ discussed in Section \ref{subsec:permutation-completion}, ChatGPT identified the extremely useful papers of Zeindler \cite{zeindler} and Maples-Nikeghbali-Zeindler \cite{maples-nikeghbali-zeindler} studying features of permutations under these measures, which we used to greatly simplify the proof of Theorem \ref{thm:long-paths} (see Remark \ref{rmk:saddle} for a brief explanation of our original argument). (3) ChatGPT was used to generate the diagram representations of elements of $R_n$ that appear several times throughout the paper, as well as to write the code to generate Figures \ref{fig:rank}, \ref{fig:cycles}, and \ref{fig:paths}. (4) Finally, ChatGPT was asked to review the paper for errors, typos, and typesetting issues. These tasks were performed using GPT-6 Astra and GPT-6.1 Sol.

\section{Background and Notation}
\label{sec:notation-literature}

The rook monoid has generated a surprisingly rich literature. Section \ref{subsec:various-notations} reviews various ways of representing elements of $R_n$ (as matrices and diagrams, along with one-row and path-cycle notation). Section \ref{subsec:appearances-algebra} reviews appearances in algebra, including Bruhat decomposition and Schur--Weyl duality. Section \ref{subsec:semigroup-connection} reviews the semigroup literature on $R_n$ (inverse semigroups, Preston--Wagner theorem). Section \ref{subsec:appearances-probability} collects further references in combinatorics, probability and statistics. Section \ref{subsec:geo-grp} discusses an appearance of $R_n$ in the context of geometric group theory, which makes use of probabilistic results like the ones we prove. It emerges that $R_n$ is a widely studied basic object.

\subsection{Various notations}
\label{subsec:various-notations}

The rook monoid is sometimes defined as the set of one-to-one partial functions $\sigma:[n]\to[n]$. Here $[n]=\{1,2,\dots,n\}$ and a partial function $\sigma:[n]\to[n]$ is a function whose domain $I(\sigma)\subseteq[n]$ and image $J(\sigma)\subseteq [n]$ are subsets of $[n]$. Using $0$ as an extra ``junk symbol,'' such a $\sigma$ may be written in two row notation
\begin{equation*}
    \begin{matrix}
        1 & 2 & \dots & n \\
        \sigma(1) & \sigma(2) & \dots & \sigma(n)
    \end{matrix}
\end{equation*}
with $\sigma(i)=0$ if $i$ is not in $I(\sigma)$. Thus
$$
\begin{matrix}
    1 & 2 & 3 & 4 & 5 \\
    0 & 5 & 2 & 4 & 0
\end{matrix}
$$
denotes a $\sigma$ with $I(\sigma)=\{2,3,4\}$, $J(\sigma)=\{2,4,5\}$. Any two partial functions may be composed with the convention that every partial function $[n]\to[n]$ also maps the ``junk symbol" $0$ to itself. We will follow Solomon's conventions (see, e.g., \cite{solomon-length}), in which elements of the rook monoid are composed left-to-right and act from the right. 

If only the second row is recorded, this gives an obvious one row notation $\sigma(1)\sigma(2)\dots\sigma(n)$ (so $05240$ for the example). A string in $[n]\cup\{0\}$ corresponds to a partial one-to-one function iff no symbol in $\{1,2,\dots,n\}$ is repeated.

Another convenient notation represents $R_n$ as a diagram algebra: $\sigma\in R_n$ is pictured via two copies of $[n]$ with an edge from $i\in I(\sigma)$ to $\sigma(i)$: 
\begin{center}
\begin{tikzpicture}[x=0.8cm,y=0.85cm]
    \foreach \i in {1,...,5} {
        \node (top\i) at (\i,1) {$\i$};
        \node (bottom\i) at (\i,0) {$\i$};
    }
    \draw (top2.south) -- (bottom5.north);
    \draw (top3.south) -- (bottom2.north);
    \draw (top4.south) -- (bottom4.north);
\end{tikzpicture}
\end{center}
This realizes $R_n$ as a generating set of a canonical subalgebra of the partition algebra, alongside other well-known subalgebras including the Brauer and Temperley-Lieb algebras.

The matrix representation represents $R_n$ as an $n\times n$ binary matrix $M_{ij}=\delta_{j,\sigma(i)}$: in the example, this gives the matrix
$$
\begin{array}{c@{\;}c}
    & \begin{array}{ccccc}1&2&3&4&5\end{array} \\
    \begin{array}{c}1\\2\\3\\4\\5\end{array}
    & \begin{pmatrix}
        0&0&0&0&0\\
        0&0&0&0&1\\
        0&1&0&0&0\\
        0&0&0&1&0\\
        0&0&0&0&0
    \end{pmatrix}.
\end{array}
$$
Thus the nonzero rows are indexed by $I(\sigma)$ and the nonzero columns by $J(\sigma)$.

A final useful notation, analogous to cycle notation for permutations, is the path-cycle notation for $\sigma\in R_n$. This is easily explained by example. Consider
\begin{center}
\begin{tikzpicture}[x=0.7cm,y=0.85cm]
    \node at (0,0.5) {$\sigma=$};
    \foreach \i in {1,...,10} {
        \node (top\i) at (\i,1) {$\i$};
        \node (bottom\i) at (\i,0) {$\i$};
    }
    \draw (top1.south) -- (bottom2.north);
    \draw (top2.south) -- (bottom3.north);
    \draw (top5.south) -- (bottom7.north);
    \draw (top6.south) -- (bottom5.north);
    \draw (top7.south) -- (bottom6.north);
    \draw (top8.south) -- (bottom10.north);
\end{tikzpicture}
\end{center}
This $\sigma$ takes $5\mapsto 7\mapsto 6\mapsto 5$, giving a cycle of length $3$. For the other elements of $[n]$, however, the ``cycles" end with an element not in $I(\sigma)$, and thus do not form genuine cycles. We call these components paths (in the literature, they are sometimes also called ``chains.") The $\sigma$ above takes $1\mapsto 2\mapsto 3$, giving a path of length $3$; and takes $8\mapsto 10$, giving a path of length $2$. Finally, $4$ and $9$ are in neither the domain nor the image, and thus each contribute a path of length $1$.

Paths are denoted $(i_1,i_2,\dots,i_k]$, and cycles are denoted as $(j_1,j_2,\dots,j_k)$. Thus the $\sigma$ above becomes
$$
(1\ 2\ 3](4](5\ 7\ 6)(8\ 10](9].
$$
The length of a path or cycle is the number of elements (so $(i]$ has length $1$). If $a_i$ denotes the number of paths of length $i$ and $b_j$ denotes the number of cycles of length $j$ ($1\leq i,j\leq n$), clearly
$$
\sum_{i=1}^n ia_i+\sum_{j=1}^n jb_j=n.
$$
The symmetric group $S_n$ acts on both sides of $R_n$ and by conjugation. Mirroring the theory for $S_n$, orbits of the conjugation action are labeled by pairs of partitions $(\lambda,\mu)$ with $\lambda\vdash k$ and $\mu\vdash n-k$ for some $0\leq k\leq n$, where the partitions are given explicitly by $\lambda=(1^{a_1}2^{a_2}\dots n^{a_n})$ and $\mu=(1^{b_1}2^{b_2}\dots n^{b_n})$. Hence, $\lambda$ encodes the ``path type" of $\sigma$ and $\mu$ the cycle type. Section \ref{sec:paths-cycles} extends this analogy with the theory for $S_n$ to develop a cycle index polynomial and uses it to do enumeration and probability.

\subsection{Appearances in algebra}
\label{subsec:appearances-algebra}

One mathematically appealing appearance of $R_n$ occurs in generalizing row reduction and the Bruhat decomposition from $\mathrm{GL}_n(\F_q)$ to $\mathrm{Mat}_n(\F_q)$. In fact, any field $\F$ is permissible.
Recall that, if $B$ is the set of upper triangular matrices in $\mathrm{GL}_n(\F)$, the Bruhat decomposition says
$$
\mathrm{GL}_n(\F)=\coprod_{w\in S_n} BwB
\qquad\text{(with $w$ a permutation matrix).}
$$
This can be proved and understood by analyzing row reduction bringing $M\in\mathrm{GL}_n(\F)$ to upper triangular form. The permutation $w$ appears as the ``pivoting permutation'' of this algorithm. A crystal clear description with examples begins Roger Howe's wonderful article \cite{howe}.

Of course, row reduction works for singular matrices, and Renner \cite{renner} showed that the rook monoid replaces $S_n$ when $\mathrm{GL}_n$ is replaced by its Zariski closure $\mathrm{Mat}_n$:
$$
\mathrm{Mat}_n(\F)=\coprod_{\sigma\in R_n} B\sigma B.
$$
This is one instance of a general phenomenon. If $G\subset \mathrm{GL}_n$ is a connected reductive algebraic group over an algebraically closed field and $M$ is its Zariski closure in $\mathrm{Mat}_n$, then Renner showed that $M$ has a Bruhat decomposition with cells indexed by a finite inverse monoid, now known as the Renner monoid, whose group of units is the Weyl group of $G$ \cite{renner}. These Renner monoids have a serious literature. We recommend the introductory accounts of Louis Solomon \cite{solomon-reductivemonoids} and the amazing account of Michel Brion \cite{brion}. These articles have full references to the seminal work of Renner and Putcha. Probability theory for $S_n$ aimed at illuminating the complexity analysis of row reduction for $\mathrm{GL}_n(\F_q)$ can be found in \cite{diaconis-simper}. Our work in the present paper extends this to $\mathrm{Mat}_n(\F_q)$. This motivates the (open) problem of extending this analysis to other Renner monoids.

The Bruhat decomposition is part of a deep understanding of groups with $(B,N)$ pairs and buildings. A fascinating extension of this to the rook monoid appears in work of Mahir Can and Lex Renner \cite{can-renner}.

A different appearance of $R_n$ in algebra begins with Louis Solomon's extension of Schur--Weyl duality. Consider $\mathrm{GL}_n(\C)$ acting on $V$, an $n$-dimensional vector space over $\C$. Then $\mathrm{GL}_n(\C)$ acts on $V^{\otimes m}$ (coordinatewise). The symmetric group $S_m$ acts on $V^{\otimes m}$ via place permutations. Classical Schur--Weyl duality says that these actions commute and each generates the full commutant of the other. The importance of this fact cannot be overstated, from Schur's thesis developing the representation theory of $\mathrm{GL}_n(\C)$ through today's Schur functions and Schur algebras.

Solomon \cite[Section 5]{solomon-reps} found an extension involving the rook monoid. To replace $S_m$ with $R_m$ in the above construction, Solomon replaces $V$ with $U=V\oplus\C$. In this setting, $G=\mathrm{GL}_n(\C)$ acts on $U=V\oplus\C$ by acting trivially on $\C$, and $R_m$ acts on $U^{\otimes m}$ by ``generalized place permutations", which use the extra factor of $\C$ in each copy of $U$ to encode the action of $\sigma\in R_m$ on factors that $\sigma$ takes to $0$. Solomon shows that the commutant $\Hom_G(U^{\otimes m},U^{\otimes m})$ is generated by the action of $R_m$ by generalized place permutations:

\begin{theorem}[Solomon]
\label{thm:solomon-duality}
    Let $V$ be a vector space of finite dimension over a field $\F$ of characteristic $0$. Let $U=V\oplus\F$. Let $G=\mathrm{GL}(V)$ act on $U$ and hence on $U^{\otimes m}$ by fixing $\F$. Let
    $$
    \rho:R_m\to\mathrm{End}(U^{\otimes m})
    $$
    be the representation defined by generalized place permutations. If $\dim V\geq m$, then
    $$
    \F R_m\to\Hom_G(U^{\otimes m},U^{\otimes m})
    $$
    is an isomorphism of algebras.
\end{theorem}
As corollaries, Solomon shows how this gives an explicit description of all the irreducible representations of $R_n$. Solomon's development is beautiful ``hands on'' combinatorics and linear algebra. A modern development due to Carlos Andr\'e and In\^es Martins \cite{andre-matrins} reformulates Solomon's work using extensions of the classical Schur algebras of \cite{green}. As they discuss, analogous results also hold for subgroups of $\mathrm{GL}_n$, such as $O_n$ and $S_n$.

Solomon's earlier papers on the structure of the rook monoid \cite{solomon-length, solomon-reps} have been developed in many directions ($q$-rook and Hecke algebras, planar rook algebras, etc.) by Tom Halverson, Arun Ram and many coauthors. Full references may be found in \cite{andre-matrins}. We return to \cite{solomon-length} in Section \ref{sec:length-distribution} when discussing Solomon's length function $\ell(\sigma)$.

\subsection{The semigroup connection}
\label{subsec:semigroup-connection}

Readers with primary focus in algebra, probability or combinatorics may well not be aware of the wealth of development in finite semigroup theory. With apology to our semigroup friends, here is a brief outsider's guide to this literature (soon enough we will focus on inverse semigroups and the rook monoid).

A splendid, readable, introductory text is Alan Cain's ``Nine Chapters on the Semigroup Art'' \cite{cain}, freely available online. Lallement's ``Semigroups and Combinatorial Applications'' \cite{lallement}, and Steinberg's ``Representation Theory of Finite Monoids'' \cite{steinberg} are accessible textbooks. Classical texts by Clifford and Preston \cite{clifford-preston} or Howie \cite{howie} are also useful. We have found Everitt's ``The Sympathetic Sceptic's Guide to Semigroup Representations'' \cite{everitt} full of life. All of these books pay due diligence to the three pillars of finite semigroup theory: the Green relations, simple semigroups and the Krohn--Rhodes theorem.

At the other extreme, there is a standalone book devoted completely to the rook monoid \cite{lipscomb}. This has lots of hands on examples, done in detail.

While semigroups don't have inverses in the usual sense (unless they are groups), there is a substitute. For any $\sigma$ in the rook monoid $R_n$, there is a unique $\sigma^*$ (namely, the transpose of $\sigma$) satisfying
$$
\sigma=\sigma\sigma^*\sigma
\quad\text{and}\quad
\sigma^*=\sigma^*\sigma\sigma^*.
$$
In general semigroups, any $\sigma^*$ satisfying these equations is called an ``inverse" of $\sigma$. Semigroups admitting unique inverses are called ``inverse semigroups'' with their own large literature. We recommend Mark Lawson's ``Inverse Semigroups'' \cite{lawson}. Although $\sigma\sigma^*$ and $\sigma^*\sigma$ are in general not the identity even in inverse monoids, in $R_n$ (and in any inverse semigroup) they are both idempotent; the idempotents of an inverse semigroup therefore can be thought of as ``partial" identity elements. Each idempotent of an inverse semigroup lies in a unique maximal subgroup, where it serves as the identity element. In $R_n$, for example, $\sigma\sigma^*$ is the identity map on $I(\sigma)$ and acts as the identity element of the subgroup of $R_n$ consisting of all bijections from $I(\sigma)$ to itself. Similarly, $\sigma^*\sigma$ is the identity on $J(\sigma)$.

The rook monoid plays a similar role for inverse semigroups that the symmetric group plays for groups. Just as Cayley's theorem says every finite group is a subgroup of $S_n$ for some $n$, the Preston--Wagner theorem says that every finite inverse semigroup has an embedding into $R_n$ for some $n$. This justifies calling the rook monoid the ``symmetric inverse semigroup," and allows features of the rook monoid to be transferred to any finite inverse semigroup (as in, for instance, \cite[Lemma 5.9]{cain}).

Semigroups with inverses that need not be unique are called ``regular" and have their own large literature. For example, the transformation semigroup $T_n$ of all functions $f:[n]\to[n]$ under composition is regular but not inverse and any finite semigroup can be embedded in a transformation semigroup. Surprisingly, there is a huge enumerative-probabilistic literature for $T_n$. See the survey in \cite[Section 4]{diaconis-semigroups}.

All of the books above have chapters on inverse and regular monoids and so many references to the humble rook monoid.

\subsection{Appearances in probability, combinatorics and statistics}
\label{subsec:appearances-probability}

A curious probabilistic appearance of the rook monoid appears in Ulam's random recurrence, studied in Kac \cite{kac}. Define
$$
a_1=1,\qquad a_{n+1}=a_n+a_{U_n}
\quad\text{with $U_n$ uniformly chosen in $\{1,2,\dots,n\}$.}
$$
Let $\mu_n=\E(a_n)$, the expected value of $a_n$. A simple argument shows that
$$
\mu_{n+1}=\mu_n+\frac{1}{n}\sum_{k=1}^n\mu_k.
$$
Using this, induction shows that
$$
\mu_{n+1}=\frac{|R_n|}{n!}\sim\frac{c e^{2\sqrt n}}{n^{1/4}},
\qquad c=\frac{1}{2\sqrt{\pi e}},
$$
using (\ref{eqn:cardinality-asymptotic}). Kac and later authors study higher moments of $a_n$, as well as other similar random recurrences. See \cite{clifford-stirzaker} for a review. It is natural to ask for a more refined description of $a_n$ (e.g., a limit theorem) or for a closer connection of $\mu_{n+1}=|R_n|/n!$ to a random process on $R_n$, $n=1,2,\dots$.

We have not found much enumerative-probabilistic literature of the type developed here but certainly the paper of Daly and Pudwell \cite{daly-pudwell} qualifies. They develop the burgeoning field of ``pattern avoidance'' for $\sigma$ random in $R_n$. Their well written paper has a good literature review. There is also a more combinatorial survey of $R_n$ due to Ganyushkin and Mazorchuk \cite{ganyushkin-mazorchuk}. They prove a variety of recurrences and relations for the cardinalities of $R_n$ and various subsets of interest, including a careful study of the set of nilpotent elements of $R_n$ (elements consisting entirely of paths). In addition, they study the orbits of elements of $[n]$ under the natural action of $R_n$. Although their paper has a more combinatorial flavor, their results raise natural probabilistic questions—for instance, it would be worthwhile to formulate probabilistic versions of their Theorems 3 and 4. 

The rook monoid also plays a prominent role in two recent papers \cite{hamaker-rhoades}, \cite{celano-rhoades} in algebraic combinatorics (symmetric function theory). The Murnaghan-Nakayama rule gives a combinatorial algorithm for evaluating irreducible characters of $S_n$ at elements of $S_n$. Irreducible characters of $S_n$ naturally extend linearly to functions on $\C[S_n]$, but evaluating these functions is not easy; in general, the only available approach is to apply the Murnaghan-Nakayama rule $n!$ times and use linearity. In \cite{hamaker-rhoades}, Hamaker and Rhoades give a more efficient combinatorial algorithm for evaluating irreducible characters of $S_n$ at elements of $\C[S_n]$ of the form
$$
\mathrm{Lift}(\sigma)=
\sum_{\substack{w\in S_n\\w(i)=\sigma(i)\text{ for all }i\in I(\sigma)}}w \in \C[S_n]
$$
for some $\sigma\in R_n$. Their approach leverages the decomposition of $\sigma$ into paths and cycles and symmetric function theory. In the course of their work, they apply the Frobenius characteristic to $R\mathrm{Lift}(\sigma)$ (where $R$ is the Reynolds operator) to associate to each $\sigma\in R_n$ an ``atomic symmetric function" whose factorization reflects the decomposition of $\sigma$ into paths and cycles \cite[Section 4]{hamaker-rhoades}. Subsequently, Celano and Rhoades \cite{celano-rhoades} showed that the combinatorial character-evaluation algorithm is closely related to the combinatorics of the forgotten symmetric functions $f_\lambda$ and that, in fact, the atomic symmetric function associated to a $\sigma\in R_n$ of path type $\lambda$ and cycle type $\mu$ is (up to a scalar) simply $f_\lambda p_\mu$, where $p_\mu$ is the power-sum symmetric function of type $\mu$. This suggests that many results about the combinatorics of $R_n$ ought to have restatements in the language of symmetric functions, just as is the case for $S_n$ (e.g., \cite[Section 7.24]{stanley}).

A yet different development is a possible application to statistics(!). Suppose a population of $N$ people rank order $n$ items but the statistician is only given partial information about each full ranking. This gives rise to $\sigma_1,\sigma_2,\dots,\sigma_N\in R_n$, a collection of partial rankings in $R_n$. The statistician's job is to summarize these, hopefully finding structure and patterns, perhaps with the aim of making inferences about the collection of full rankings (what's a good guess for the number of rankers who ranked item $i$ first, $1\leq i\leq n$?).

For fully ranked data a host of techniques are available \cite{marden}. Diaconis \cite{diaconis-ranking} uses Fourier analysis on $S_n$ to build useful summaries. This entailed developing a fast Fourier transform for $S_n$ \cite{diaconis-rockmore}. In \cite{malandro-rockmore}, Malandro and Rockmore develop an FFT for the rook monoid and suggest using the Fourier transform of
$$
f(\sigma)=\#\text{ rankers producing partial rank $\sigma$}.
$$
Malandro's thesis \cite{malandro} and later papers develop this.

\subsection{An application in geometric group theory}
\label{subsec:geo-grp}
The rook monoid also makes—perhaps surprising—appearances in geometric group theory, in the context of studying questions about the typical properties of randomly chosen groups. One approach to making these questions precise involves choosing a method of generating random finitely-generated subgroups of free groups and investigating the typical properties of the resulting groups. A natural (and popular) method is the ``random words model" for random finitely generated subgroups of free groups: for fixed $r$ and $k$, start with the free group $F_r$ on $r$ letters and take the subgroup generated by $k$ uniformly random words of length at most $n$. One can try to determine (for each $n$, or as $n\to\infty$) the probability that a group generated in this manner will have a given property. Further details and extensive references for this—as well as the ideas in the remainder of this section—can be found in \cite{bassino-martino-etc}.

Bassino, Nicaud, and Weil \cite{bassino-nicaud-weil} have suggested a different parametrization of finitely generated subgroups of $F_r$ which leads to different limiting results. A quick sketch is as follows. Write $A=\{a_1,\dots,a_r\}$ for the generating set of $F_r$. An $A$-graph is a finite graph $\Gamma=(V,E)$ with vertex set $V$ and edges $E\subset V\times A\times V$ such that 
\begin{align*}
    (u,a,v),(u,a,v')\in E&\text{ implies }v=v',\text{ and} \\
    (u,a,v),(u',a,v)\in E&\text{ implies }u=u';
\end{align*}
informally, the middle entry of each tuple serves as a label for the edge. An $A$-graph is connected if it is connected as an ordinary (undirected) graph. A vertex $v\in V$ is a leaf if it occurs only once among all triples in $E$, and an $A$-graph $\Gamma$ is $v$-trim if no vertex but possibly $v$ is a leaf. Finally, a pair $(\Gamma, v)$ with $v\in V$ is admissible if it is connected and $v$-trim. Stallings associated to each finitely generated subgroup $H$ of $F_r$ a unique admissible pair of the form $(\Gamma, 1)$, now called the Stallings graph of $H$. Thus, we can generate random finitely generated subgroups of $F_r$ by generating random Stallings graphs. 

In \cite{bassino-nicaud-weil}, Bassino, Nicaud, and Weil show that this can be done via a rejection algorithm involving the rook monoid. Namely, for each element $a_i\in A$ $(1\leq i\leq r)$, generate a uniform $\sigma^{(i)}_n\in R_n$. Then let $\Gamma$ be the $A$-graph with vertices labeled by the integers $1,2,\dots,n$ and with an edge $(k,a_i,\ell)$ whenever $\sigma^{(i)}_n(k)= \ell$. In other words, each $\sigma_n^{(i)}$ determines the edges of $\Gamma$ labeled by $a_i$. They prove that the resulting graph $(\Gamma,1)$ is admissible with probability tending to $1$ as $n\to\infty$. This requires control over the path and cycle structure of random $\sigma_n\in R_n$ for $n$ large. For their purposes, the sorts of limit theorems we prove in this paper are not needed. But the underlying techniques—for instance, the saddle-point method and Hayman admissibility—can be used to prove many of our results as well (see Remark \ref{rmk:saddle}, for example). We hope that our limit theorems may be useful in understanding fine properties of their algorithm.

\section{Distribution of rank}
\label{sec:rank-distribution}

For $\sigma\in R_n$, let $|\sigma|=\rank\sigma$ be the number of nonzero entries in $\sigma$. Here $S_n\times S_n$ acts on both sides of $R_n$ and it is easy to see \cite[Section 2]{solomon-length} that this action preserves the rank and that
$$
R_n^r=\{\sigma\in R_n:|\sigma|=r\},\qquad 0\leq r\leq n,
$$
are the orbits of this action. Of course $|R_n^r|=\binom{n}{r}^2r!$.

The proof of Theorem \ref{thm:rank} uses a classical connection between the rook monoid and Laguerre polynomials. These are the usual orthogonal polynomials $\{L_k(x)\}_{k=0}^\infty$ for the standard exponential distribution with density $e^{-x}$ on $[0,\infty)$. The rook polynomial
$$
R_n(x)=\sum_{r=0}^n |R_n^r|x^r
$$
is the generating function of the size of $R_n^r$. Riordan \cite[Section 7.4]{riordan} shows that
\begin{equation}
\label{eqn:laguerre-polynomials}
R_n(x)=n!x^nL_n\parens{-\frac{1}{x}}.
\end{equation}
For example, when $n=4$,
$$
\begin{aligned}
R_4(x)&=24x^4+96x^3+72x^2+16x+1,\\
L_4(x)&=\frac{1}{24}(x^4-16x^3+72x^2-96x+24).
\end{aligned}
$$
One can directly use known asymptotics for Laguerre polynomials to prove Theorem \ref{thm:rank}. We take a different approach. Since orthogonal polynomials have all real zeros \cite{chihara}, so does $R_n(x)$, and Harper's method \cite{pitman} can be harnessed to prove a central limit theorem. See \cite{godsil, stanley, heerten-sambale-thale, michelen-sahasrabudhee} for much further development.
These references show $(|R_n^r|)_{r=0}^n$ is unimodal and log-concave (note that they are not symmetric). 

\begin{proposition}
\label{prop:rank-mean-variance}
For $\sigma_n$ uniformly chosen in $R_n$, let $\mu_n = \E|\sigma_n|$ and $v_n^2 = \Var(|\sigma_n|)$. Then
$$
\begin{aligned}
\mu_n&=n-\sqrt{n} + \frac{3}{4}+O(n^{-1/2}), \qquad
v_n^2= \frac{\sqrt{n}}{2} + O(1).
\end{aligned}
$$
\end{proposition}
\begin{proof}
The relation $r|R_n^r| = n^2 |R_{n-1}^{r-1}|$ gives 
$$
\mu_{n-1} = \frac{\E|\sigma_n|^2 - \mu_n}{\mu_n},
$$
and the relation $r|R_n^r| = (n-r+1)^2|R_n^{r-1}|$ gives
$$
\mu_n = n^2 - 2n\mu_n + \E|\sigma_n|^2.
$$
Combining and rearranging, we have
$$
\mu_n = \frac{n^2}{2n - \mu_{n-1}}.
$$
Using this relation, we argue by induction that 
$$
n + \frac{3}{4} - \sqrt{n+1}\leq \mu_n\leq n+\frac{3}{4} - \sqrt{n},
$$
from which the desired asymptotic for $\mu_n$ follows immediately. Certainly this holds for $n=1$, where $\mu_n = \frac{1}{2}$. For the induction, note that $x\mapsto n^2/(2n-x)$ is increasing for $x<2n$, so the inequality for $\mu_{n-1}$ implies
$$
\frac{n^2}{n +\sqrt{n} + 1/4} \leq \mu_n \leq \frac{n^2}{n + \sqrt{n-1} + 1/4}.
$$
Rewriting the lower bound in terms of $t:=\sqrt{n}$ and simplifying, we have
$$
\mu_n \geq t^2 + \frac{3}{4} - t - \frac{4(2t+1)-1}{4(2t+1)^2}. 
$$
The desired lower bound follows because
$$
\frac{4(2t+1)-1}{4(2t+1)^2} \leq \frac{1}{2t+1} \leq \frac{1}{\sqrt{t^2+1} + t}\leq \sqrt{t^2 + 1} - t = \sqrt{n+1} - \sqrt{n}.
$$
A similar argument with $t = \sqrt{n+1}$ establishes the upper bound as well, completing the induction. 

To prove the asymptotic for $v_n^2$, note that our earlier calculations give
$$
v_n^2 = \E|\sigma_n|^2 - (\E|\sigma_n|)^2 = (2n+1)\mu_n -n^2 - \mu_n^2 = -\parens{\mu_n - n - \frac{1}{2}}^2 + n + \frac{1}{4}.
$$
Substituting in $\mu_n = n-\sqrt{n} + \frac{3}{4} + O(n^{-1/2})$ gives the desired asymptotic. 
\end{proof}

Since the generating function $\E x^{|\sigma_n|}=\frac{1}{|R_n|}R_n(x)$ has all real zeros, Harper's method, as in \cite{pitman}, shows that $|\sigma_n|$ has the same distribution as a sum of $n$ independent Bernoulli random variables,
$$
|\sigma_n|\overset{d}{=}X_1+X_2+\dots+X_n,
$$
with $\Pr(X_i=1)=p_i$, $\Pr(X_i=0)=1-p_i$ ($1\leq i\leq n$), for some probabilities $p_i$ depending on the zeroes of $R_n(x)$. Regardless of the values of the $p_i$, a refinement of the Berry-Esseen theorem \cite[Eq. 24]{pitman} gives the non-asymptotic estimate of the following theorem.

\begin{theorem}
\label{thm:rank-berry-esseen}
With notation as above, for all $n\geq2$,
$$
\sup_{-\infty<x<\infty}
\left|\Pr\left\{\frac{|\sigma_n|-\mu_n}{v_n}\leq x\right\}
-\frac{1}{\sqrt{2\pi}}\int_{-\infty}^x e^{-t^2/2}\,dt\right|
\leq\frac{0.7975}{v_n},
$$
and
$$
\frac{|\sigma_n| - (n-\sqrt{n})}{n^{1/4}/\sqrt{2}}\Rightarrow N(0,1).
$$
\end{theorem}
\begin{proof}
    The non-asymptotic estimate is a direct application of \cite[Eq. 24]{pitman}. For the second claim, write 
    $$
    \frac{|\sigma_n| - (n-\sqrt{n})}{n^{1/4}/\sqrt{2}} = \frac{v_n}{n^{1/4}/\sqrt{2}} \frac{|\sigma_n| - \mu_n}{v_n} + \frac{\mu_n - (n-\sqrt{n})}{n^{1/4}/\sqrt{2}}.
    $$
    Then $(|\sigma_n| - \mu_n)/v_n\Rightarrow N(0,1)$, meanwhile Proposition \ref{prop:rank-mean-variance} says $v_n / (n^{1/4} / \sqrt{2})\to 1$ and $(\mu_n - (n - \sqrt{n}))/(n^{1/4}/\sqrt{2})\to 0$. 
\end{proof}
\begin{remark}
    In the language of semigroup theory, this theorem describes the distribution of the $\mathcal{J}$-classes of $R_n$. Recall that $\sigma_n\mathcal{J}\sigma'_n$ iff $R_n \sigma_nR_n = R_n \sigma'_n R_n$, or, equivalently, iff $|\sigma_n| = |\sigma'_n|$ (in which case the set $R_n \sigma_nR_n = R_n \sigma'_n R_n$ is simply $\bigcup_{r\leq |\sigma_n|} R_n^r$). Hence the above theorem gives the limiting distribution of the $\mathcal{J}$-class of a uniform element of $R_n$.
\end{remark}
\begin{remark}
The exact values of $\mu_n$ and $v_n^2$ used in the non-asymptotic estimate of Theorem \ref{thm:rank-berry-esseen} can be computed directly (i.e., without using the recurrences of Proposition \ref{prop:rank-mean-variance}) in terms of the quantities $|R_k|$ by way of the following formula for the factorial moments of $|\sigma_n|$. Writing $\ff{r}{m}=r(r-1)\dots(r-m+1)$, 
we have
\begin{align*}
\sum_{r=m}^n\ff{r}{m}|R_n^r|
&=\sum_{r=m}^n\ff{r}{m}\binom{n}{r}^2r!\\
&=\sum_{r=m}^n\ff{r}{m}\parens{\frac{\ff{n}{m}}{\ff{r}{m}}}^2\binom{n-m}{r-m}^2r!\\
&=(\ff{n}{m})^2|R_{n-m}|,
\end{align*}
where the second equality uses $\binom{n}{k}=\frac{n}{k}\binom{n-1}{k-1}$. Therefore, for example, 
$$
\mu_n = n^2\frac{|R_{n-1}|}{|R_n|}
$$
and
$$
v_n^2=n^2(n-1)^2\frac{|R_{n-2}|}{|R_n|}+\mu_n-\mu_n^2.
$$
With these values in hand, Pitman's paper \cite{pitman} gives further theorems which apply to the distribution of $|\sigma_n|$. These include precise bounds for the mode (since the distribution is not symmetric for fixed $n$, this is not obvious). It further gives large deviations bounds.
\end{remark}

\section{Paths and cycles}
\label{sec:paths-cycles}

As explained in Section \ref{sec:notation-literature}, an element $\sigma\in R_n$ can be decomposed into disjoint paths and cycles.

\begin{example}
\label{ex:paths-cycles-eight}
The partial permutation
\begin{center}
\begin{tikzpicture}[x=0.62cm,y=0.85cm]
    \node at (0,0.5) {$\sigma=$};
    \foreach \i in {1,...,8} {
        \node (top\i) at (\i,1) {$\i$};
        \node (bottom\i) at (\i,0) {$\i$};
    }
    \draw (top1.south) -- (bottom3.north);
    \draw (top3.south) -- (bottom4.north);
    \draw (top5.south) -- (bottom6.north);
    \draw (top6.south) -- (bottom7.north);
    \draw (top7.south) -- (bottom5.north);
    \draw (top8.south) -- (bottom8.north);
    \node[anchor=west] at (8.5,0.5) {$ =  (134](2](567)(8)$};
\end{tikzpicture}
\end{center}
has a path $(2]$ of length 1, a path $(134]$ of length 3, the $3$-cycle $(567)$ and the $1$-cycle (fixed point) $(8)$.
\end{example}

For $\sigma_n\in R_n$, let $a_i = a_i(\sigma_n)$ be the number of paths of length $i$, $1\leq i\leq n$, and $b_j = b_j(\sigma_n)$ be the number of cycles of length $j$. Thus
$$
\sum_{i=1}^n ia_i+\sum_{j=1}^n jb_j=n.
$$
The symmetric group $S_n\subseteq R_n$ acts on $R_n$ by conjugation. As explained in Section \ref{sec:notation-literature}, the path-cycle type of $\sigma_n$ indexes the orbits of this action.

The enumeration of permutations by cycle type is a healthy, classical subject \cite{shepp-lloyd, arratia-barbour-tavare-ewens}. The aim of this section is to begin a parallel development for $\sigma_n$ uniformly chosen in $R_n$. In particular, Section \ref{subsec:polya-theory} develops a path-cycle generating function in the spirit of P\'olya theory. Section \ref{subsec:small-paths-cycles} illustrates the utility of this generating function by applying it to prove Poisson limit theorems for the joint distribution of short cycles and paths, i.e., for $(a_i(\sigma_n))_{i=1}^k$ and $(b_j(\sigma_n))_{j=1}^k$ with fixed $k$. 

\subsection{P\'olya theory}
\label{subsec:polya-theory}
Introduce indeterminates $(x_i)_{i\geq 1}$ and $(y_j)_{j\geq 1}$. To each $\sigma_n\in R_n$, we associate the monomial
$$
\prod_{i=1}^n x_i^{a_i(\sigma_n)}\prod_{j=1}^n y_j^{b_j(\sigma_n)}.
$$
With this association in mind, define the generating function
$$
Z_n(x_1\dots x_n;y_1\dots y_n)
=\frac{1}{|R_n|}\sum_{\sigma\in R_n}\prod_{i=1}^n x_i^{a_i(\sigma)}\prod_{j=1}^n y_j^{b_j(\sigma)},
$$
and let
$$
Z(t)=\sum_{n=0}^\infty\frac{t^n|R_n|}{n!}Z_n(x_1\dots x_n;y_1\dots y_n).
$$
This always makes sense as a formal power series in $\C[x_1,x_2,\dots,,y_1,y_2,\dots][[t]]$, and it converges for $|t|,|x_i|,|y_j|<1$.

\begin{theorem}
\label{thm:path-cycle-generating-function}
The generating function $Z(t)$ satisfies
\begin{equation}
\label{eqn:path-cycle-generating-function}
Z(t)=\prod_{i=1}^\infty e^{x_it^i}\prod_{j=1}^\infty e^{y_jt^j/j}.
\end{equation}
\end{theorem}
\begin{proof}
Let $(\mathbf{a},\mathbf{b})=(a_1\dots a_n;b_1\dots b_n)$ with $a_i,b_j\in\N$ satisfying $\sum_{i=1}^n ia_i+\sum_{j=1}^n jb_j=n$, and write $|(\mathbf{a},\mathbf{b})|$ for the number of $\sigma\in R_n$ of this path-cycle type.

We claim
$$
|(\mathbf{a},\mathbf{b})|=\frac{n!}{\prod_{i=1}^n a_i!\prod_{j=1}^n j^{b_j}b_j!}.
$$
Indeed, the orbit-stabilizer theorem applied to the conjugation action of $S_n$ on $R_n$ says
$$
|(\mathbf{a},\mathbf{b})| = \frac{n!}{|\text{isotropy subgroup}|}.
$$
Permutations fixing a rook element of type $(\mathbf{a},\mathbf{b})$ can permute the paths of length $i$ among themselves ($a_i!$ choices), permute the $i$-cycles among themselves ($b_i!$ choices), and cyclically permute the entries of each $i$-cycle ($i^{b_i}$ choices overall). 

To prove the theorem, first expand the exponentials:
$$
\prod_{i=1}^\infty e^{x_it^i}\prod_{j=1}^\infty e^{y_jt^j/j}
=\prod_{i=1}^\infty\parens{\sum_{a_i=0}^\infty\frac{(x_it^i)^{a_i}}{a_i!}}
\prod_{j=1}^\infty\parens{\sum_{b_j=0}^\infty\frac{(y_jt^j/j)^{b_j}}{b_j!}}.
$$
Collecting powers of $t$, it follows that the right-hand side above equals
\begin{align*}
&\sum_{n=0}^\infty t^n
\sum_{\substack{(\mathbf{a},\mathbf{b})\\\sum ia_i+\sum jb_j=n}}
\prod_i\frac{x_i^{a_i}}{a_i!}\prod_j\frac{y_j^{b_j}}{j^{b_j}b_j!}\\
&\qquad=\sum_{n=0}^\infty\frac{t^n}{n!}
\sum_{\substack{(\mathbf{a},\mathbf{b})\\\sum ia_i+\sum jb_j=n}}
\prod_i x_i^{a_i}\prod_j y_j^{b_j}|(\mathbf{a},\mathbf{b})|\\
&\qquad=\sum_{n=0}^\infty\frac{t^n|R_n|}{n!}Z_n(x_1\dots x_n;y_1\dots y_n).
\end{align*}
\end{proof}

\begin{corollary}
\label{cor:rook-generating-function}
Setting all $x_i,y_j=1$ gives the well known generating function for $|R_n|$:
\begin{equation}
\label{eqn:rook-generating-function}
\sum_{n=0}^\infty\frac{t^n}{n!}|R_n|=\frac{e^{t/(1-t)}}{1-t}.
\end{equation}
\end{corollary}

Following \cite{shepp-lloyd}, Theorem \ref{thm:path-cycle-generating-function} has a simple probabilistic interpretation. Recall the Poisson distribution $\mathrm{Pois}_\lambda(j)=e^{-\lambda}\lambda^j/j!$ has generating function
$$
\E_\lambda(z^W)=\sum_{j=0}^\infty z^j\mathrm{Pois}_\lambda(j)=e^{\lambda(z-1)}.
$$

For $0<t<1$, define a probability measure $Q_t$
on $\N$ by
$$
Q_t(n)=\frac{1}{R(t)}\frac{t^n|R_n|}{n!},\qquad R(t)=\frac{e^{t/(1-t)}}{1-t}.
$$
Multiplying both sides of (\ref{eqn:path-cycle-generating-function}) by $1/R(t)$ gives
\begin{equation}
\label{eqn:poisson-interp-pgf}
\sum_{n=0}^\infty Q_t(n)Z_n(x_1,\dots,x_n;y_1,\dots,y_n) = \frac{Z(t)}{R(t)} = \prod_{i=1}^\infty e^{(x_i - 1)t^i}\prod_{j=1}^\infty e^{(y_j-1) t^j/j}.
\end{equation}
The right-hand side is the product of generating functions of Poisson random variables with means $t^i$ and $t^j/j$ ($1\leq i,j\leq \infty$). Interpreting the left-hand side as a probability generating function yields
\begin{corollary}
\label{cor:random-size-poisson}
Pick $N\in\N$ with $\Pr\{N=n\}=Q_t(n)$, and pick $\sigma_N\in R_N$ uniformly. Let $(a_i)_{i\geq 1}$, $(b_j)_{j\geq 1}$ be the path and cycle counts of $\sigma_N$. Then $(a_i)_{i\geq 1}$, $(b_j)_{j\geq 1}$ are jointly independent with $a_i\sim\mathrm{Pois}_{t^i}$ and $b_i\sim\mathrm{Pois}_{t^i/i}$ for each $i\geq 1$.
\end{corollary}
\begin{proof}
    The left-hand side of (\ref{eqn:poisson-interp-pgf}) is
    $$
    \E_t\parens{\prod_{i=1}^\infty x_i^{a_i}\prod_{j=1}^\infty y_j^{b_j}},
    $$
    where the expectation is taken under the given two-step sampling procedure with the given value of $t$.
\end{proof}

As shown by \cite{shepp-lloyd} and \cite{fristedt}, this stochastic representation can be extremely useful. One can first prove statements about the independent variables $(a_i)_{i\geq 1}$, $(b_j)_{j\geq 1}$ with carefully chosen parameters $t_n$ so $\E_{Q_t}(N)=n$, and then use Tauberian arguments (or complex analysis) to transfer the results to $R_n$.

\subsection{Distribution of small path and cycle lengths}
\label{subsec:small-paths-cycles}

As an introductory example of the techniques above, suppose $\sigma_n\in R_n$ is chosen uniformly, and consider the distribution of $a_1(\sigma_n)$, the number of paths of length $1$ in $\sigma_n$. Using the notation of Section \ref{subsec:polya-theory}, set $x_1=x$ and $x_2=x_3=\dots=y_1=y_2=\dots = 1$. Then
$$
Z_n(x,1\dots1;1\dots1)=\E x^{a_1(\sigma_n)}
$$
(with $\E_n$ indicating the uniform distribution on $R_n$), so using Theorem \ref{thm:path-cycle-generating-function} gives 
$$
\sum_{n\geq 0}\frac{t^n|R_n|}{n!}\E x^{a_1(\sigma_n)} = \frac{1}{1-t}e^{t(x-1) + t/(1-t)}.
$$
Differentiating $k$ times in $x$ and setting $x=1$ gives
$$
\sum_{n\geq 0} \frac{t^n|R_n|}{n!} \E(\ff{a_1(\sigma_n)}{k}) = t^k\frac{e^{t/(1-t)}}{1-t}.
$$
Equating coefficients gives
$$
\E\ff{a_1(\sigma_n)}{k}=\frac{n!}{|R_n|}\frac{|R_{n-k}|}{(n-k)!}.
$$
For fixed $k$ and large $n$, this is asymptotic to
$$
e^{-2\sqrt{n}+2\sqrt{n-k}}\sim1
$$
by (\ref{eqn:cardinality-asymptotic}). 
Using that the Poisson distribution is determined by its moments, the method of moments now implies

\begin{proposition}
\label{prop:isolated-path-poisson}
For $\sigma_n$ uniform in $R_n$, $a_1(\sigma_n)$ has a limiting $\mathrm{Pois}_1$ distribution.
\end{proposition}

In fact, this argument is quite general.

\begin{theorem}
\label{thm:small-path-cycle-poisson}
For $\sigma_n$ uniform in $R_n$ and for fixed $N,M$, the joint distribution of
$$
a_1(\sigma_n),\dots,a_N(\sigma_n),b_1(\sigma_n),\dots,b_M(\sigma_n)
$$
converges in distribution to independent $\mathrm{Pois}_1$ (for $a_1\dots a_N$) and independent $\mathrm{Pois}_{1/j}$ (for $b_1\dots b_M$) random variables as $n\to\infty$.
\end{theorem}
\begin{proof}
Argue as for Proposition \ref{prop:isolated-path-poisson}, working with variables $x_1,x_2,\dots,x_N,y_1,y_2,\dots,y_M$ (and setting the rest equal to $1$). Differentiating $k_1,\dots, k_N$ times in $x_1,\dots, x_N$ and $\ell_1,\dots,\ell_M$ times in $y_1,\dots,y_M$, evaluating at $1$, and equating coefficients of $t$ gives a closed form expression for
$$
\E\prod_{i=1}^N\ff{a_i(\sigma_n)}{k_i}\prod_{j=1}^M\ff{b_j(\sigma_n)}{\ell_j}
$$
as a product asymptotic to
$$
1^{k_1}\dots1^{k_N}\cdot1^{\ell_1}\parens{\frac{1}{2}}^{\ell_2}\dots\parens{\frac{1}{M}}^{\ell_M}.
$$
Uniqueness of moments completes the proof.
\end{proof} 

\section{Limit Theorems via Transfer from \texorpdfstring{$S_n$}{Sₙ}}
\label{sec:transfer}
While the methods of the previous section could likely be pushed further, a more efficient approach to proving limit theorems in the spirit of Theorem \ref{thm:small-path-cycle-poisson} is to transfer analogous results from $S_n$. In this section, we explain this elementary method and use it to obtain limit theorems for a large variety of features of uniform elements of $R_n$, including the lengths of long and short cycles and paths; the total number of cycles, paths, inversions, and descents; the number of inversions and descents occurring in cycles.

In each case, we make use of the following elementary transfer theorem, which may be seen as a particularly simple case of more general random-index theorems (see, e.g., \cite{korolev}). However, it is so simple that it is easier to give a direct proof than to recognize it as a special case of more general results.

Suppose $(Z_n)_{n\geq 1}$ and $(J_n)_{n\geq 1}$ are sequences of real- and integer-valued random variables (respectively) on the same probability space, with $J_n\to\infty$ in probability. Suppose further that $(Y_k)_{k\geq 1}$ is a sequence of real-valued random variables such that (1) for each integer $j$ where $\Pr(J_n = j) > 0$,
$$
\mcL(Z_n\mid J_n = j) = \mcL(Y_j),
$$
where $\mcL$ denotes the law of a random variable, and (2) there are deterministic sequences $(\mu_n)_{n\geq 1}$ and $(v_n)_{n\geq 1}$ with
$$
X_n := \frac{Y_n - \mu_n}{v_n}\Rightarrow X
$$
for some random variable $X$.

Let $(c_n)_{n\geq 1}$ and $(d_n)_{n\geq 1}$ be deterministic sequences in $\R$, and let
$$
U_n = \frac{v_{J_n}}{d_n}, \qquad V_n = \frac{\mu_{J_n} - c_n}{d_n}.
$$
\begin{theorem}
\label{thm:general-transfer}
Given the preceding setup, if $(U_n,V_n)\Rightarrow (U,V)$ for some random variables $U$ and $V$, then 
$$
\frac{Z_n - c_n}{d_n}\Rightarrow UX +V
$$
with $X$ independent of $(U,V)$.
\end{theorem}
\begin{proof}
    Write 
    $$
    T_n = \frac{Z_n - \mu_{J_n}}{v_{J_n}}.
    $$
    It suffices to show that $(U_n,V_n,T_n)\Rightarrow (U,V,X)$ with $X$ independent of $U,V$, since then the result follows from the continuous mapping theorem for weak convergence and the fact that
    $$
    U_n T_n + V_n = \frac{Z_n - c_n}{d_n}.
    $$
    
    To show this joint convergence, it in turn suffices to show that for any bounded continuous functions $f:\R^2\to\R$ and $g:\R\to\R$, we have 
    \begin{equation}
    \label{eqn:moment-convergence}
    \E [f(U_n,V_n)g(T_n)]\to \E f(U,V)\E g(X).
    \end{equation}
    Write $a_k= \E g(X_k)$ and $a = \E g(X)$, so $a_k\to a$ and
    $$
    \E(g(T_n) \mid J_n) = a_{J_n}
    $$
    by hypothesis. Now note that $(U_n,V_n)$ depends only on $J_n$, so conditioning on $J_n$ yields
    \begin{align*}
        | \E[f(U_n,V_n)g(T_n)] - \E f(U_n,V_n)\E g(X) |&\leq \norm{f}_\infty \E|a_{J_n} - a| \\
        &\leq \norm{f}_\infty (2\norm{g}_\infty \Pr(J_n < M) + \sup_{m\geq M}|a_m - a|)
    \end{align*}
    for any positive integer $M$. The right-hand side goes to $0$ (first take $M$ large to make the second term small, then pick $n$ large to make the first term small). Thus $|\E[f(U_n,V_n)g(T_n)] -\E f(U_n,V_n)\E g(X)|\to 0$. Since $(U_n,V_n)\Rightarrow (U,V)$, the desired convergence (\ref{eqn:moment-convergence}) follows. 
\end{proof}

In our typical applications of this theorem, $Z_n$ will be some feature $F$ of a uniform $\sigma_n\in R_n$, i.e., $Z_n = F(\sigma_n)$ for $\sigma_n$ uniform. To each $\sigma_n\in R_n$ we will assign an integer $\alpha(\sigma_n)$ and a permutation $\beta(\sigma_n)\in S_{\alpha(\sigma_n)}$ so that $F(\sigma_n) = F'(\beta(\sigma_n))$ for some feature $F'$ of permutations. Then $J_n = \alpha(\sigma_n)$ for $\sigma_n$ uniform, and $Y_k = F'(\pi_k)$ for $\pi_k\in S_k$ distributed according to the distribution of $\beta(\sigma_n)$ conditional on $J_n = \alpha(\sigma_n) = k$. In each case, the $Y_k$ will satisfy some classical limit theorem, giving us $\mu_k$ and $v_k$, and we will prove a limit theorem for $J_n$. Combining these limit theorems with our understanding of the distribution of $\beta(\sigma_n)$ conditional on $J_n = k$, we will then pick $c_n$ and $d_n$ in such a way that $U_n$ and $V_n$ converge.

In Section \ref{subsec:permutation-part}, we will take $\beta(\sigma_n)$ to be the permutation part $w(\sigma_n)$ of an element $\sigma_n\in R_n$, which is defined to be the product of the cycles of $\sigma_n$. Using $w(\sigma_n)$, we prove limit theorems characterizing the lengths of short and long cycles, the total number of cycles, and inversions and descents among the permutation part of elements of $R_n$.

In Section \ref{subsec:permutation-map}, we take $\beta(\sigma_n)$ to be the permutation map $v(\sigma_n)$, which is the standardization of the bijection $I(\sigma_n)\to J(\sigma_n)$ determined by $\sigma_n$ between its domain and image. Using $v(\sigma_n)$, we prove limit theorems for the number of descents and inversions of elements of $R_n$.

Finally, in Section \ref{subsec:permutation-completion}, we take $\beta(\sigma_n)$ to be the permutation completion $\tau(\sigma_n)$, which is obtained from $\sigma_n$ by turning all paths into cycles. Using $\tau(\sigma_n)$, we prove a limit theorem for the lengths of the longest paths of elements of $R_n$. We also give an alternative proof of Theorem \ref{thm:rank-berry-esseen} in the form of a limit theorem for the number of paths of $\sigma_n$.

There is, of course, a seemingly inexhaustible supply of limit theorems for features of random permutations in the literature beyond those we have mentioned so far. See \cite{fulman}, \cite{arratia-tavare} or even the Wikipedia page on {\hypersetup{urlbordercolor={1 0 0}}\href{https://en.wikipedia.org/wiki/Random_permutation_statistics}{random permutation statistics}}. It is too large a project to manually transfer each of these results to the rook monoid (the results change!). But the moral of the story is that most any result can be transferred from $S_n$ to $R_n$. 

\subsection{The permutation part \texorpdfstring{$w(\sigma_n)$}{w(σₙ)} of \texorpdfstring{$\sigma_n\in R_n$}{σₙ ∈ Rₙ}}
\label{subsec:permutation-part}

For $\sigma_n\in R_n$, the union of the cycles in $\sigma_n$ forms the permutation part of $\sigma_n$, denoted $w(\sigma_n)$. Let $N(\sigma_n)=\sum_{j=1}^n jb_j$ denote the size of $w(\sigma_n)$. We will apply Theorem \ref{thm:general-transfer} in this section by taking $\beta(\sigma_n) = w(\sigma_n)$.

\begin{example}
\label{ex:permutation-part-ten}
Suppose $\sigma$ is given by
$$
\begin{tikzpicture}[x=0.7cm,y=0.85cm,baseline=-0.5ex]
    \foreach \i in {1,...,10} {
        \node (top\i) at (\i,1) {$\i$};
        \node (bottom\i) at (\i,0) {$\i$};
    }
    \draw (top1.south) -- (bottom3.north);
    \draw (top3.south) -- (bottom2.north);
    \draw (top4.south) -- (bottom6.north);
    \draw (top6.south) -- (bottom7.north);
    \draw (top7.south) -- (bottom4.north);
    \draw (top8.south) -- (bottom10.north);
    \draw (top10.south) -- (bottom8.north);
\end{tikzpicture}
$$
Then $w(\sigma)=(467)(8\ 10)$ and $N(\sigma)=5$. Clearly $0\leq N(\sigma)\leq n$ and, given $N(\sigma)=k$, $w(\sigma)$ may be regarded as a permutation in $S_k$ by standardization. In the example, the standardization is $(123)(45)$. Since this section studies features of permutations that are not affected by standardization (e.g., cycle decomposition, descents, etc.), we will implicitly standardize $w(\sigma)$ for convenience.
\end{example}

\subsubsection{Distribution of \texorpdfstring{$w(\sigma_n)$}{w(σₙ)} and \texorpdfstring{$N(\sigma_n)$}{N(σₙ)}} In order to apply Theorem \ref{thm:general-transfer}, we need to know the distribution of $w(\sigma_n)$ conditional on $N(\sigma_n)$ and the distribution of $N(\sigma_n)$.

\begin{lemma}
\label{lem:permutation-part-conditional-uniform}
    If $\sigma_n$ is uniform in $R_n$, then the distribution of $w(\sigma_n)$ conditional on $N(\sigma_n) = m$ is uniform on $S_m$.
\end{lemma}
\begin{proof}
    This is (almost) obvious: given $s\in S_m$, the number of $\sigma_n\in R_n$ with $w(\sigma_n) = s$ is simply
    $
    \binom{n}{m}p_{n-m},
    $
    where $p_{n-m}$ is the number of elements of $R_{n-m}$ consisting entirely of paths (equivalently, with trivial permutation part), and this quantity depends only on $m$, not $s$. (For what it's worth, 
    $$
    p_k = |R_k| - k|R_{k-1}|
    $$
    because 
    $$
    \sum_{n=0}^\infty \frac{t^n p_n}{n!} = e^{t/(1-t)} = (1-t)\sum_{n=0}^\infty \frac{t^n |R_n|}{n!},
    $$
    where the first equality comes from an appropriate modification of the proof of Theorem \ref{thm:path-cycle-generating-function}.)
\end{proof}

The next two theorems describe the distribution of $N(\sigma_n)$.

\begin{theorem}
\label{thm:permutation-size-tail}
Let $N(\sigma_n)$ be the size of the permutation part of $\sigma_n\in R_n$. Then for each $0\leq j\leq n$,
$$
\Pr(N(\sigma_n)\geq j)=\frac{n!|R_{n-j}|}{(n-j)!|R_n|}.
$$
\end{theorem}
\begin{proof}
In Theorem \ref{thm:path-cycle-generating-function}, set $x_1=x_2=\dots=x_n=1$, $y_j=y^j$. Then
$$
Z_n(1\dots1;y\ y^2\dots y^n)=\frac{1}{|R_n|}\sum_{\sigma_n\in R_n}y^{N(\sigma_n)}.
$$
Theorem \ref{thm:path-cycle-generating-function} yields
$$
\sum_{n=0}^\infty\frac{t^n|R_n|}{n!}\E(y^{N(\sigma_n)})
=\frac{e^{t/(1-t)}}{1-yt}=\frac{1-t}{1-yt}R(t),
$$
where $R(t)=\sum_{n=0}^\infty\frac{t^n|R_n|}{n!}$. Multiplying out,
$$
\frac{R(t)}{1-yt}=\sum_{n=0}^\infty t^n\sum_{j=0}^n\frac{y^j|R_{n-j}|}{(n-j)!}.
$$
Thus
$$
\frac{(1-t)R(t)}{1-yt}
=\sum_{n=0}^\infty t^n\sum_{j=0}^n y^j\parens{\frac{|R_{n-j}|}{(n-j)!}-\frac{|R_{n-j-1}|}{(n-j-1)!}}
$$
(adopting the convention $|R_{-1}|/(-1)!=0$).
Equating coefficients of $t$ and then of $y^j$ gives
$$
\Pr(N(\sigma)=j)=\frac{n!}{|R_n|}\parens{\frac{|R_{n-j}|}{(n-j)!}-\frac{|R_{n-j-1}|}{(n-j-1)!}}.
$$
Summing this over $k\geq j$ proves the result.
\end{proof}

\begin{remark}
\label{rmk:permutation-part-alt-proof}
In the spirit of \cite{ganyushkin-mazorchuk}, there is also a combinatorial proof of this theorem that defines a bijection 
$$
\Phi_{n,j}:\{\sigma\in R_n\mid N(\sigma)\geq j\}\to[n]^{\underline{j}}\times R_{n-j},
$$
where $[n]^{\underline{j}}$ denotes the set of ordered $j$-tuples with entries in $[n]$ and all distinct entries. Taking cardinalities and dividing by $|R_n|$ then recovers the theorem.

For each $n$, let $F_n:S_n\to [n]^{\underline{n}}$ be a bijection associating each permutation to an ordered $n$-tuple (word) with entries in $[n]$ and all distinct entries. If $A$ is any $k$-subset of $[n]$, then $F_k$ also determines a bijection $S_A\to A^{\underline{k}}$ via the unique order-preserving bijection $A\to [k]$; by abuse of notation, we will denote these bijections by $F_k$ as well.

Having chosen our $F_n$, form $\Phi_{n,j}$ as follows: For $\sigma\in R_n$ with $N(\sigma) = k\geq j$, let $p(\sigma)$ denote the path part of $\sigma$, and write $F_k(w(\sigma)) = (c_1,\dots,c_k)$—note that here we do not standardize $w(\sigma)$. Then $F_{k-j}^{-1}(c_{j+1},c_{j+2},\dots,c_k)$ is a permutation on $\{c_{j+1},\dots,c_k\}$. Hence, the product $p(\sigma)F_{k-j}^{-1}(c_{j+1},c_{j+2},\dots,c_k)$ is a partial permutation on $[n]\setminus \{c_1,c_2,\dots,c_j\}$, which determines a partial permutation $\sigma'$ on $[n-j]$ (i.e., an element of $R_{n-j}$) by standardizing. Define 
$$
\Phi_{n,j}(\sigma) = ((c_1,c_2,\dots,c_j),\sigma')\in [n]^{\underline{j}}\times R_{n-j}.
$$
This is a bijection because the tuple $(c_1,c_2,\dots,c_j)$ allows us to undo the relabeling and because the $F_n$ are bijections.

For example, suppose we pick each $F_n$ to be the map taking each permutation to its representation in one-line notation. Let 
$$
\sigma = (132](467)(5](8\ 10)(9]\in R_{10}.
$$
Then $N(\sigma) = 5$, so we can compute, say, $\Phi_{10,2}(\sigma)$ as follows. We have $p(\sigma) = (132](5](9]$ and $w(\sigma) = (467)(8\ 10)$, so $F_5(w(\sigma)) = (6,7,4,10,8)$ and
$$
p(\sigma)F_3^{-1}(4, 10, 8) = (132](5](9](4)(8\ 10).
$$
Relabeling gives $\sigma' = (132](5](7](4)(68)$ and
$$
\Phi_{10,2}(\sigma) = ((6,7),(132](5](7](4)(68)).
$$
\end{remark}

The formula of Theorem \ref{thm:permutation-size-tail} can be used to give a limit theorem for $N(\sigma_n)$ for $\sigma_n\in R_n$ uniform, as $n\to\infty$.
\begin{theorem}
\label{thm:permutation-size-limit}
For $\sigma_n\in R_n$ uniform, $N(\sigma_n)/\sqrt{n}\Rightarrow \mathrm{Exp}_1$ as $n\to\infty$.
\end{theorem}
\begin{proof}
From Theorem \ref{thm:permutation-size-tail},
$$
\Pr(N(\sigma_n)\geq\sqrt{n}t)
=\frac{n!}{|R_n|}\frac{|R_{n-\lceil\sqrt{n}t\rceil}|}{(n-\lceil\sqrt{n}t\rceil)!}.
$$
From (\ref{eqn:cardinality-asymptotic}),
$$
\frac{|R_n|}{n!}\sim\frac{ce^{2\sqrt{n}}}{n^{1/4}},\qquad\text{for }c=\frac{1}{2\sqrt{e\pi}}.
$$
Using this,
$$
\Pr\left\{\frac{N(\sigma_n)}{\sqrt{n}}\geq t\right\}
\sim e^{-2\sqrt{n}+2\sqrt{n-\lceil\sqrt{n}t\rceil}}.
$$
Finally,
$$
-\sqrt{n}+\sqrt{n-\lceil\sqrt{n}t\rceil}
=-\sqrt{n}+\sqrt{n}-\frac{t}{2}+O\parens{\frac{1}{\sqrt{n}}}.
$$
Thus 
$$
\Pr\left\{\frac{N(\sigma_n)}{\sqrt{n}}\geq t\right\} \to e^{-t},
$$
as required.
\end{proof}

\subsubsection{Limit theorems for features of \texorpdfstring{$w(\sigma_n)$}{w(σₙ)}}
\label{subsubsec:permutation-feature-limits}

Theorem \ref{thm:permutation-size-limit}, Lemma \ref{lem:permutation-part-conditional-uniform}, and Theorem \ref{thm:general-transfer} allow transferring classical probability for $s$ uniform in $S_n$ to $w(\sigma_n)$ for $\sigma_n$ uniform in $R_n$.

\medskip
\begin{enumerate}[(a),
    leftmargin=0pt,
    labelindent=0pt,
    labelsep=0.5em,
    labelwidth=0pt,
    align=right
]
\item \textit{Long cycles.} For $\pi_n\in S_n$, let $L(\pi_n)$ be the length of the longest cycle in $\pi_n$. Goncharov \cite{goncharov} determined the limiting distribution of $L(\pi_n)/n$, which is now known as the Dickman distribution $D$ (see \cite{knuth-pardo} and \cite{shepp-lloyd} for further development). This distribution has cumulative distribution function given by 
$$
F_D(x) = \begin{cases}
    0 & x\leq 0 \\
    \rho(1/x) & 0\leq x\leq 1\\
    1& x\geq 1,
\end{cases}
$$
where $\rho$ is the Dickman function given by $\rho(x) = 1$ for $0\leq x\leq 1$ and $x\rho'(x) = -\rho(x-1)$ for $x>1$.

The length of the longest cycle of $\sigma_n\in R_n$ is equal to $L(w(\sigma_n))$, so the following gives a limit theorem for  the length of the longest cycle.

\begin{theorem}
\label{thm:longest-cycle-limit}
For $\sigma_n$ uniform in $R_n$,
$$
\frac{L(w(\sigma_n))}{\sqrt{n}}\Rightarrow W D,
$$
where $W$ and $D$ are independent with $\mathrm{Exp}_1$ and Dickman distributions, respectively.
\end{theorem}
\begin{proof}
    Apply Theorem \ref{thm:general-transfer}. Here $Z_n= L(w(\sigma_n))$ and $J_n = N(\sigma_n)$, so Theorem \ref{thm:permutation-size-limit} shows $J_n\to\infty$ in probability. By Lemma \ref{lem:permutation-part-conditional-uniform}, $w(\sigma_n)$ is uniform on $S_{N(\sigma_n)}$, so we may take $Y_j = L(s_j)$ for $s_j\in S_j$ uniform. By the classical limit theorem \cite{goncharov, shepp-lloyd, knuth-pardo}, 
    $$
    \frac{Y_n}{n}\Rightarrow D
    $$
    for $D$ a random variable with the Dickman distribution, so we take $X = D$, $\mu_n = 0$, and $v_n = n$. 

    In order to make $U_n$ and $V_n$ converge, Theorem \ref{thm:permutation-size-limit} says we should take $c_n = 0$ and $d_n = \sqrt{n}$, so then $U_n\Rightarrow W$ for $W\sim\mathrm{Exp}_1$ and $V_n\Rightarrow 0$. It follows automatically that $(U_n,V_n)\Rightarrow( W,0)$. Thus Theorem \ref{thm:general-transfer} says
    $$
    \frac{L(w(\sigma_n))}{\sqrt{n}}\Rightarrow WD.
    $$
\end{proof}
The convergence in distribution is illustrated in Figure \ref{fig:cycles}.

\begin{figure}
    \centering
    \includegraphics[width=1\linewidth]{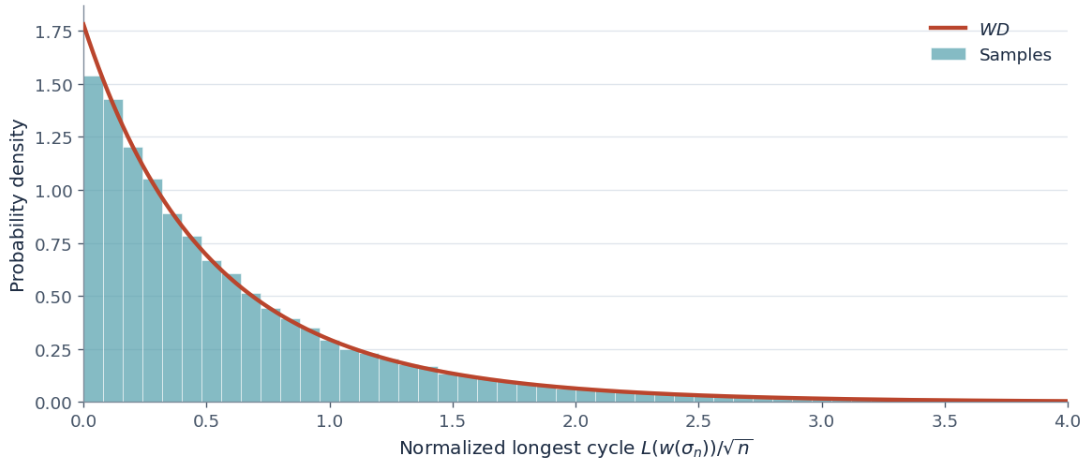}
    \caption{Scaled length of the longest cycle of 100,000 uniformly sampled elements of $R_{10000}$ (blue) vs. the limit distribution $WD$ (red).}
    \label{fig:cycles}
\end{figure}

\begin{remark}
Vershik and Shmidt \cite{vershik-shmidt} determined the joint limiting distribution of the $k$ largest cycles of $\pi_n\in S_n$. This transfers over to $R_n$ exactly in the same way as in Theorem \ref{thm:longest-cycle-limit}. More precisely, suppose $\mathbf{L}(\pi_n) = (L_i(\pi_n))_{i\geq 1}$, where $L_i(\pi_n)$ is the length of the $i$th longest cycle of the permutation $\pi_n$ and equal to $0$ if $\pi_n$ has fewer than $i$ cycles, so $\mathbf{L}(\pi_n)/n\Rightarrow \mathbf{PD}(0,1)$, where $\mathbf{PD}(0,1)$ denotes the Poisson-Dirichlet distribution (see, e.g., \cite{arratia-barbour-tavare-coupling}). If $\sigma_n\in R_n$ is uniform, then $\mathbf{L}(w(\sigma_n))/\sqrt{n}\Rightarrow W\mathbf{PD}(0,1)$, where $W\sim\mathrm{Exp}_1$ is independent of the Poisson-Dirichlet term, by applying an analogue of Theorem \ref{thm:general-transfer} for vector-valued $Z_n$. (Such an analogue is no harder to prove; we stated Theorem \ref{thm:general-transfer} for scalar-valued random variables to reduce notational clutter.) As before, the cycle lengths of $w(\sigma_n)$ are the same as the cycle lengths of $\sigma_n$ itself, so this gives a limit theorem for the lengths of the longest cycles of uniform $\sigma_n\in R_n$.
\end{remark}

\item\textit{Descents in $w(\sigma_n)$.} The number of descents $d(\pi_n)$ for $\pi_n\in S_n$ is
$$
d(\pi_n)=\#\{i:\pi_n(i+1)<\pi_n(i),\ 1\leq i\leq n-1\}.
$$
Classical limit theory shows that
$$
\frac{d(\pi_n)-\frac{n-1}{2}}{\sqrt{n/12}}\Rightarrow N(0,1).
$$
For $\sigma_n\in R_n$, we can consider $d(w(\sigma_n))$. Note that this is not the same as
$$
d(\sigma_n) := \#\{i:\sigma_n(i+1) < \sigma_n(i),\ 1\leq i \leq n-1\},
$$
where the inequality holds only when both $\sigma_n(i),\sigma_n(i+1)$ are both nonzero. 
The former counts descents in the standardized permutation part of $\sigma_n$, whereas the latter counts descents in $\sigma_n$ itself. (When we write $d(\pi_n)$ for $\pi_n\in S_n$, we refer to the former, and when we write $d(\sigma_n)$ for $\sigma_n\in R_n$, we mean the latter.) The following limit theorem describes the limiting distribution of $d(w(\sigma_n))$; a limit theorem for $d(\sigma_n)$ is in the next section.

\begin{theorem}
\label{thm:descents-exponential-limit}
For $\sigma_n$ uniform in $R_n$,
$$
\frac{d(w(\sigma_n))}{\sqrt{n}/2}\Rightarrow \mathrm{Exp}_1.
$$
\end{theorem}
\begin{proof}
Again, we apply Theorem \ref{thm:general-transfer} with $Z_n = d(w(\sigma_n))$, $J_n = N(\sigma_n)$, and $Y_j = d(s_j)$ for $s_j\in S_j$ uniform. In light of the classical limit theorem, we have $X_n\Rightarrow X$ for $X\sim N(0,1)$ by taking $\mu_n = (n-1)/2$ and $v_n = \sqrt{n/12}$. By Theorem \ref{thm:permutation-size-limit}, we want to take $d_n = \sqrt{n}/2$ and $c_n = 0$, so then $U_n\to 0$ in probability and 
$$
V_n = \frac{(N(\sigma_n) - 1)/2}{\sqrt{n}/2}\Rightarrow W
$$
with $W\sim\mathrm{Exp}_1$. Thus $(U_n,V_n)\Rightarrow(0,W)$ automatically, so the theorem follows from Theorem \ref{thm:general-transfer}.
\end{proof}

\begin{remark}
Chatterjee and Diaconis \cite{chatterjee-diaconis} show that the joint limiting distribution of
$$
\parens{\frac{d(\pi_n) - (n-1)/2}{\sqrt{n/12}},\frac{d(\pi_n^{-1}) - (n-1)/2}{\sqrt{n/12}}}
$$
is a standard bivariate normal distribution. This result transfers as well, again using a suitable analogue of Theorem \ref{thm:general-transfer} for vector-valued random variables:
$$
\parens{\frac{d(w(\sigma_n))}{\sqrt{n}/2},\frac{d(w(\sigma_n)^{-1})}{\sqrt{n}/2}}\Rightarrow (W,W),\qquad W\sim\mathrm{Exp}_1.
$$
Note that the coordinates are no longer independent. 
\end{remark}

\item\textit{Inversions in $w(\sigma_n)$.} For a permutation $\pi_n\in S_n$, the number of inversions is 
$$
\inv(\pi_n)=\#\{(i,j): i<j,\pi_n(i)>\pi_n(j)\}.
$$
Just as in the case of descents, we may consider $\inv(w(\sigma_n))$ for $\sigma_n\in R_n$ uniform. Note that $\inv(w(\sigma_n))$ is not the same as
$$
\inv(\sigma_n) := \# \{(i,j): i<j, \sigma_n(i)>\sigma_n(j)\},
$$
where again the inequality holds only when both $\sigma_n(i)$ and $\sigma_n(j)$ are nonzero.
Both of these quantities have interpretations in terms of diagrams. (As in the case of descents, we differentiate between the two contextually: $\inv(\pi_n)$ for $\pi_n\in S_n$ denotes the former whereas $\inv(\sigma_n)$ for $\sigma_n\in R_n$ refers to the latter.) Here, we give a limit theorem for $\inv(w(\sigma_n))$; a limit theorem for $\inv(\sigma_n)$ is provided in the next section. 

Classical limit theory \cite[pg. 256]{feller_vol1} shows for $\pi_n$ uniform in $S_n$,
$$
\frac{\inv(\pi_n)-\frac{n^2}{4}}{n^{3/2}/6}\Rightarrow N(0,1).
$$
\begin{theorem}
\label{thm:inversions-exponential-limit}
For $\sigma_n$ uniform in $R_n$,
$$
\frac{\inv(w(\sigma_n))}{n/4}\Rightarrow W^2,\qquad W\sim \mathrm{Exp}_1.
$$
\end{theorem}
\begin{proof}
Again apply Theorem \ref{thm:general-transfer} with $Z_n = \inv(w(\sigma_n))$ and $J_n = N(\sigma_n)$. In light of the classical limit theorem, we take $\mu_n = n^2/4$ and $v_n = n^{3/2}/6$, and then in light of Theorem \ref{thm:permutation-size-limit}, we set $c_n = 0$ and $d_n = n/4$. Then $(U_n,V_n)\Rightarrow (0,W^2)$, so the claim follows from Theorem \ref{thm:general-transfer}.
\end{proof}

\item\textit{Number of cycles.} Let $C(\pi_n)$ denote the number of cycles of the permutation $\pi_n\in S_n$. For $\sigma_n\in R_n$, note that total number of cycles $\sum_{j=1}^n b_j$ is the same as $C(w(\sigma_n))$. Classical limit theory \cite[pg. 257]{feller_vol1} shows that
$$
\frac{C(\pi_n)-\log n}{\sqrt{\log n}}\Rightarrow N(0,1).
$$

\begin{theorem}
\label{thm:number-cycles-normal-limit}
For $\sigma_n\in R_n$ uniform,
$$
\frac{C(\sigma_n)-\frac{1}{2}\log n}{\sqrt{\frac{1}{2}\log n}}\Rightarrow N(0,1).
$$
\end{theorem}
\begin{proof}
Take $Z_n = C(w(\sigma_n))$ and $J_n = N(\sigma_n)$; from the classical limit theorem, we get $\mu_n = \log n$ and $v_n = \sqrt{\log n}$. In light of Theorem \ref{thm:permutation-size-limit}, we pick $c_n = \frac{1}{2}\log n$ and $d_n = \sqrt{\frac{1}{2}\log n}$, so $U_n\to 1$ and $V_n\to 0$ in probability. The claim then follows from Theorem \ref{thm:general-transfer}.
\end{proof}

\item \textit{Small Cycles}. This final example sharpens Theorem \ref{thm:small-path-cycle-poisson} by allowing the number of cycles tracked to grow with $n$. For this example, we argue manually, without using the transfer Theorem \ref{thm:general-transfer}, because we want to control total variation distance.

For a permutation $\pi_n\in S_n$, let $b_i(\pi_n)$ denote the number of $i$-cycles of $\pi_n$.
\begin{theorem}
\label{thm:small-cycles-total-variation}
For $k$ fixed and $n$ large, the joint distribution of $\{b_i(\sigma_n)\}_{i=1}^k$ converges to independent Poisson random variables $\{B_i\}_{i=1}^k$ with $B_i\sim\mathrm{Pois}_{1/i}$, $1\leq i\leq k$. Convergence is in total variation and $k$ may be allowed to grow with $n$, provided $k=k_n=o(\sqrt{n})$.
\end{theorem}
\begin{proof}
Suppose $\pi_n$ is uniform in $S_n$ and $b_i(\pi_n)$ is the number of $i$-cycles of $\pi_n$. Write $\mathbf{b}_k(\pi_n) = (b_i(\pi_n))_{i=1}^k$ and $\mathbf{B}_k = (B_i)_{i=1}^k$. The classical result for permutations \cite{arratia-tavare} implies
$$
\norm{\mcL(\mathbf{b}_k(\pi_n)) - \mcL(\mathbf{B}_k)}_{\mathrm{TV}} \leq 2k / n,
$$ 
where $\mcL$ denotes the law (measure) of a random variable. (In fact, Arratia and Tavaré prove a stronger bound in \cite{arratia-tavare}.)

By Lemma \ref{lem:permutation-part-conditional-uniform}, $\mcL(\mathbf{b}_k(w(\sigma_n))\mid N(\sigma_n) = m) = \mcL(\mathbf{b}_k(\pi_m))$ for $\pi_m$ uniform on $S_m$. For $\sigma_n$ uniform on $R_n$,
\begin{align*}
    \norm{\mcL(\mathbf{b}_k(w(\sigma_n))) - \mcL(\mathbf{B}_k)}_\mathrm{TV} &\leq \sum_{m=0}^n \Pr(N(\sigma_n) = m)\norm{\mcL(\mathbf{b}_k(s_m)) - \mcL(\mathbf{B}_k)}_{\mathrm{TV}} \\
    &\leq \Pr(N(\sigma_n) < M) + \frac{2k}{M}
\end{align*}
for any positive integer $M\geq k$. For any $\ve>0$, take $M = \lceil \ve\sqrt{n}\rceil$. Then $M\geq k = k_n$ for sufficiently large $n$ so long as $k_n = o(\sqrt{n})$, and $2k_n/M\to 0$. As for the first term, by Theorem \ref{thm:permutation-size-limit}, 
$$
\Pr(N(\sigma_n) < M) \to 1 - e^{-\ve}.
$$
Now let $\ve\to 0$ to conclude.
\end{proof}
\end{enumerate}

\subsection{The permutation map \texorpdfstring{$v(\sigma_n)$}{v(σₙ)} of \texorpdfstring{$\sigma_n\in R_n$}{σₙ ∈ Rₙ}} 
\label{subsec:permutation-map}
Each $\sigma_n\in R_n$ is determined by its domain $I(\sigma_n)$, its range $J(\sigma_n)$, and the induced bijection $I(\sigma_n)\to J(\sigma_n)$. Standardizing this bijection gives a permutation in $S_{|\sigma_n|}$, which we denote $v(\sigma_n)$ and call the permutation map of $\sigma_n$. We will apply Theorem \ref{thm:general-transfer} in this section by taking $\beta(\sigma_n) = v(\sigma_n)$.

\begin{example}
Suppose $\sigma$ is given by
$$
\begin{tikzpicture}[x=0.7cm,y=0.85cm,baseline=-0.5ex]
    \foreach \i in {1,...,10} {
        \node (top\i) at (\i,1) {$\i$};
        \node (bottom\i) at (\i,0) {$\i$};
    }
    \draw (top1.south) -- (bottom3.north);
    \draw (top3.south) -- (bottom2.north);
    \draw (top4.south) -- (bottom6.north);
    \draw (top6.south) -- (bottom7.north);
    \draw (top7.south) -- (bottom4.north);
    \draw (top8.south) -- (bottom10.north);
    \draw (top10.south) -- (bottom8.north);
\end{tikzpicture}
$$
Then $v(\sigma) = (12)(345)(67)$. 
\end{example}

\subsubsection{Distribution of \texorpdfstring{$v(\sigma_n)$}{v(σₙ)} and \texorpdfstring{$|\sigma_n|$}{|σₙ|}}

In order to apply our transfer Theorem \ref{thm:general-transfer}, we need analogues of Lemma \ref{lem:permutation-part-conditional-uniform} (characterizing the distribution of $v(\sigma_n)$ conditional on $|\sigma_n| = k$) and Theorem \ref{thm:permutation-size-limit} (characterizing the distribution of $|\sigma_n|$ for $\sigma_n\in R_n$). The latter is given in Theorem \ref{thm:rank-berry-esseen}, and the former is just as straightforward as Lemma \ref{lem:permutation-part-conditional-uniform}:

\begin{lemma}
\label{lem:permutation-map-conditional-uniform}
If $\sigma_n$ is uniform in $R_n$, then the distribution of $v(\sigma_n)$ conditional on $|\sigma_n|= k$ is uniform on $S_k$.
\end{lemma}
\begin{proof}
This is implicit in the formula
$$
|R_n^k| = \binom{n}{k}^2 k!,
$$
which we obtain by observing that an element of $R_n^k$ may be selected by picking $k$-subsets $I(\sigma)$ and $J(\sigma)$ of $[n]$ and picking a permutation $\pi\in S_k$, all uniformly and independently. 
\end{proof}

\subsubsection{Limit theorems for features of \texorpdfstring{$v(\sigma_n)$}{v(σₙ)}}

In the previous section, we proved limit theorems for descents and inversions of $w(\sigma_n)$; at the same time, we observed that we may also define descents $d(\sigma_n)$ and inversions $\inv(\sigma_n)$ directly for elements $\sigma_n\in R_n$ by defining
$$
d(\sigma_n) := \#\{i:\sigma_n(i+1) < \sigma_n(i),\ 1\leq i \leq n-1\},
$$
and
$$
\inv(\sigma_n) := \# \{(i,j): i<j, \sigma_n(i)>\sigma_n(j)\},
$$
where the inequalities hold only when $i,i+1\in I(\sigma_n)$ or $i,j\in I(\sigma_n)$, respectively. In the case of inversions, it is easy to see that $\inv(\sigma_n) = \inv(v(\sigma_n))$, and that this quantity is the number of crossings in the diagram representation of $\sigma_n$. Thus Theorem \ref{thm:general-transfer} supplies the following limit theorem for inversions (crossings).

\begin{theorem}
    For $\sigma_n\in R_n$ uniform, we have
    $$
    \frac{\inv(\sigma_n) - n^2/4}{n^{3/2}/6}\Rightarrow N(-3,1).
    $$
\end{theorem}
\begin{proof}
    By the classical limit theorem (see Proposition \ref{prop:crossings-fixed-rank}), we have
    $$
    \frac{\inv(s_n) - n(n-1)/4}{\sqrt{n(n-1)(2n+5)/72}}\Rightarrow N(0,1)
    $$
    for $s_n\in S_n$ uniform. Now use Theorem \ref{thm:general-transfer}. We take $Z_n = \inv(\sigma_n)$ and $J_n = |\sigma_n|$. From the classical limit theorem, we want $\mu_n = n(n-1)/4$ and $v_n = \sqrt{n(n-1)(2n+5)/72}$. And in light of Theorem \ref{thm:rank-berry-esseen}, we see that $c_n = n^2/4$ and $d_n = n^{3/2}/6$ give the desired conclusion: indeed, 
    $$
    U_n = \sqrt{\frac{|\sigma_n|(|\sigma_n|-1)(2|\sigma_n| + 5)}{2n^3}}\to 1
    $$
    in probability and
    $$
    V_n = \frac{3}{2}\frac{|\sigma_n|(|\sigma_n|-1) - n^2}{n^{3/2}} = \frac{3}{2}\parens{\frac{|\sigma_n| - n}{\sqrt{n}} \frac{|\sigma_n| + n}{n} - \frac{|\sigma_n|}{n^{3/2}}} \to \frac{3}{2}(-2) = -3
    $$
    in probability. The theorem follows.
\end{proof}

Thus, in comparison with the situation for $\inv(w(\sigma_n))$ examined in Theorem \ref{thm:inversions-exponential-limit}, inversions of $\sigma_n$ have a normal limit, and $\inv(\sigma_n)$ tends to be much larger than $\inv(w(\sigma_n))$. This reflects the fact (proven in Theorem \ref{thm:permutation-size-limit}) that the permutation part of $\sigma_n$ is typically small.

In the case of descents, the situation is more complicated. In general, $d(\sigma_n)\neq d(v(\sigma_n))$ because gaps in the domain $I(\sigma_n)$ may eliminate descents present in $v(\sigma_n)$ (or, put another way, standardization of $v(\sigma_n)$ may introduce descents not present in $\sigma_n$). Consequently, before stating and proving the limit theorem for descents, we need the following lemma.

\begin{lemma}
\label{lem:descent-permutation-relation}
    For $\sigma_n\in R_n$ uniform, let $d(\sigma_n)$ denote the number of descents of $\sigma_n$ and $d(v(\sigma_n))$ denote the number of descents of the permutation map of $\sigma_n$. Then
    $$
    d(\sigma_n) = d(v(\sigma_n)) - \frac{n-|\sigma_n|}{2} + O_p(n^{1/4}).
    $$
\end{lemma}
\begin{proof}
    Suppose $I(\sigma_n) = \{a_1,a_2,\dots,a_{|\sigma_n|}\}$ with $a_1<a_2<\dots<a_{|\sigma_n|}$, and define $G(\sigma_n)  = \{1\leq j < |\sigma_n|: a_{j+1} > a_j + 1\}$. Then
    \begin{equation}
    \label{eqn:descent-permutation-relation}
    d(\sigma_n) = d(v(\sigma_n)) - |D(v(\sigma_n))\cap G(\sigma_n)|
    \end{equation}
    where $D(v(\sigma_n))$ is the descent set of $v(\sigma_n)$, i.e., the set of indices $1\leq j<|\sigma_n|$ with $v(\sigma_n)(j+1) < v(\sigma_n)(j)$.

    Our task is therefore to estimate the correction term $|D(v(\sigma_n))\cap G(\sigma_n)|$ appearing in (\ref{eqn:descent-permutation-relation}). To that end, we begin by estimating $|G(\sigma_n)|$, starting with the relation
    \begin{equation}
    \label{eqn:missing-pairs}
    |G(\sigma_n)| = |\sigma_n| - 1 - \sum_{i=1}^{n - 1}\mathbf{1}_{\{i,i+1\in I(\sigma_n)\}}.
    \end{equation}
    Since $I(\sigma_n)$ is a uniform $|\sigma_n|$-subset of $[n]$, 
    $$
    \Pr(i,i+1\in I(\sigma_n)\mid |\sigma_n| = k) = \frac{k(k-1)}{n(n-1)};
    $$
    so taking expectations in (\ref{eqn:missing-pairs}),
    $$
    \E(|G(\sigma_n)| \mid |\sigma_n| = k) = k - 1 - \frac{k(k-1)}{n} = \frac{(n-k)(k-1)}{n}.
    $$
    Thus by Markov's inequality, whenever $n-k\leq 2\sqrt{n}$, we have
    $$
    \Pr(n - |\sigma_n| - |G(\sigma_n)|>t \mid |\sigma_n| = k) \leq \frac{(n-k+1)(n-k)}{nt} \leq \frac{6}{t},
    $$
    so
    $$
    \Pr(n - |\sigma_n| - |G(\sigma_n)| > t) \leq \Pr(n - |\sigma_n| > 2\sqrt{n}) + \frac{6}{t}.
    $$
    As $n\to\infty$ the first probability goes to $0$ because $(n-|\sigma_n|)/\sqrt{n}\to 1$ in probability by Theorem \ref{thm:rank-berry-esseen}, so this says that 
    \begin{equation}
    \label{eqn:gap-rank-relation}
    |G(\sigma_n)| = n - |\sigma_n| + O_p(1).
    \end{equation}
    This is perhaps not so surprising: the difference between $n-|\sigma_n|$ and $|G(\sigma_n)|$ essentially counts how many elements of $[n]\setminus I(\sigma_n)$ are consecutive; since this set is a uniform $(n-|\sigma_n|)$-subset of $[n]$ and $n-|\sigma_n|\approx\sqrt{n}\ll n$, the number of consecutive elements should be small.

    Now we can estimate $|D(v(\sigma_n)) \cap G(\sigma_n)|$, which for convenience we denote $H(\sigma_n)$. Begin by conditioning on $I(\sigma_n) = A_n\subset [n]$; this makes $G(\sigma_n)$ deterministic, meanwhile $v(\sigma_n)$ remains uniform. This allows us to calculate moments of $H(\sigma_n)$ conditional on $I(\sigma_n) = A_n$. Write $W_j = \mathbf{1}_{\{v(\sigma_n)(j) > v(\sigma_n)(j+1)\}}$ for each $1\leq j< |\sigma_n|$, so $j\in D(v(\sigma_n))$ precisely when $W_j = 1$. Conditional on $I(\sigma_n) = A_n$, each $W_j$ is $\mathrm{Bernoulli}_{1/2}$ because $v(\sigma_n)$ is uniform. Therefore 
    $$
    \E[H(\sigma_n) \mid I(\sigma_n) = A_n] =  \frac{|G(\sigma_n)|}{2}.
    $$
    Similarly, we see $\E(W_j W_{j+1}\mid I(\sigma_n) = A_n) = 1/6$, so that
    $$
    \mathrm{Cov}(W_j,W_{j+1} \mid I(\sigma_n) = A_n) = \frac{1}{6} - \parens{\frac 1 2}^2  = -\frac{1}{12}.
    $$
    And again by uniformity of $v(\sigma_n)$, $W_j$ and $W_{j'}$ are independent when $|j-j'| > 1$. Therefore
    \begin{align*}
        \Var(H(\sigma_n) \mid I(\sigma_n) = A_n) &= \frac{|G(\sigma_n)|}{4}  - \frac{2h}{12} \leq \frac{|G(\sigma_n)|}{4}.
    \end{align*}
    where $h$ is the number of $1\leq j<|\sigma_n|$ where both $j,j+1\in G(\sigma_n)$.
    By Chebyshev's inequality, 
    $$
    \Pr\left( \left|H(\sigma_n) - \frac{|G(\sigma_n)|}{2}\right| > Mn^{1/4}\mid I(\sigma_n) =A_n\right)\leq \frac{|G(\sigma_n)|}{4M^2\sqrt{n}}
    $$
    for any $M>0$, and if $|G(\sigma_n)|\leq 2\sqrt{n}$ then this is bounded above by $1/2M^2$. 
    
    To remove the conditioning on $I(\sigma_n)$, we can therefore split into cases based on the size of $|G(\sigma_n)|$:
    $$
    \Pr\left( \left|H(\sigma_n) - \frac{|G(\sigma_n)|}{2}\right| > Mn^{1/4}\right) \leq \Pr(|G(\sigma_n)| > 2\sqrt{n}) + \frac{1}{2M^2}.
    $$
    By (\ref{eqn:gap-rank-relation}), $|G(\sigma_n)|/\sqrt{n} \to 1$ in probability, so the first term goes to $0$. It follows that $H(\sigma_n) - |G(\sigma_n)|/2 = O_p(n^{1/4})$. 
    Combining this with (\ref{eqn:gap-rank-relation}) and (\ref{eqn:descent-permutation-relation}) completes the proof.
\end{proof}

\begin{theorem}
    For $\sigma_n\in R_n$ uniform, we have
    $$
    \frac{d(\sigma_n) - n/2}{\sqrt{n/12}}\Rightarrow N(-\sqrt{12},1).
    $$
\end{theorem}
\begin{proof}
    As usual, we apply the transfer Theorem \ref{thm:general-transfer}, although in this case it does not do much heavy lifting. As suggested by the preceding lemma, we take $Z_n = d(v(\sigma_n)) + |\sigma_n|/2$ and $J_n = |\sigma_n|$ for $\sigma_n\in R_n$ uniform and $Y_j = d(\pi_j) + j/2$ for $\pi_j\in S_j$ uniform. From the classical limit theorem for descents (see the discussion before Theorem \ref{thm:descents-exponential-limit}), we take $\mu_n = n - 1/2$ and $v_n = \sqrt{n/12}$. Setting $c_n = n - \sqrt{n}$ and $d_n = \sqrt{n/12}$, we have
    $$
    U_n = \sqrt{\frac{|\sigma_n|}{n}} \to 1
    $$ 
    in probability and
    $$
    V_n = \frac{|\sigma_n| - 1/2 - n + \sqrt{n}}{\sqrt{n/12}}\to 0
    $$
    in probability. Thus
    $$
    \frac{d(v(\sigma_n)) + |\sigma_n|/2 - (n-\sqrt{n})}{\sqrt{n/12}} \Rightarrow N(0,1).
    $$
    It now follows from Lemma \ref{lem:descent-permutation-relation} that
    $$
    \frac{d(\sigma_n) - n/2 + \sqrt{n}}{\sqrt{n/12}}\Rightarrow N(0,1),
    $$
    as desired.
\end{proof}

Again, in comparison with the situation for $d(w(\sigma_n))$ examined in Theorem \ref{thm:descents-exponential-limit}, descents of $\sigma_n$ have a normal limit, and $d(\sigma_n)$ tends to be much larger than $d(w(\sigma_n))$, again reflecting the fact that the permutation part of $\sigma_n$ is typically small.

\subsection{The permutation completion \texorpdfstring{$\tau(\sigma_n)$}{τ(σₙ)} of \texorpdfstring{$\sigma_n\in R_n$}{σₙ ∈ Rₙ}}
\label{subsec:permutation-completion}
For $\sigma_n\in R_n$, the permutation completion $\tau(\sigma_n)\in S_n$ is the permutation obtained by turning all paths of $\sigma_n$ into cycles. 

\begin{example}
Suppose $\sigma$ is given by
$$
    \begin{tikzpicture}[x=0.7cm,y=0.85cm,baseline=-0.5ex]
    \foreach \i in {1,...,10} {
        \node (top\i) at (\i,1) {$\i$};
        \node (bottom\i) at (\i,0) {$\i$};
    }
    \draw (top1.south) -- (bottom3.north);
    \draw (top3.south) -- (bottom2.north);
    \draw (top4.south) -- (bottom6.north);
    \draw (top6.south) -- (bottom7.north);
    \draw (top7.south) -- (bottom4.north);
    \draw (top8.south) -- (bottom10.north);
    \draw (top10.south) -- (bottom8.north);
\end{tikzpicture}
$$
so $\sigma = (132](467)(5](8\ 10)(9]$. Then $\tau(\sigma) = (132)(467)(5)(8\ 10)(9)\in S_{10}$.
\end{example}

The utility of the permutation completion is perhaps not so clear. It turns out that the permutation completion is well-suited to studying features related to paths of elements of $R_n$ because turning paths into cycles allows us to use existing limit theorems for cycles of permutations to derive analogous results for the paths of partial permutations. Following this approach, we will give limit theorems for the length of the long paths and an alternative proof of the distribution of the rank (Theorem \ref{thm:rank-berry-esseen}). 

\subsubsection{Distribution of \texorpdfstring{$\tau(\sigma_n)$}{τ(σₙ)}}
Unlike in the cases of $w(\sigma_n)$ and $v(\sigma_n)$, the permutation completion $\tau(\sigma_n)$ always lies in $S_n$, rather than a random $S_k$ for some $k\leq n$; hence there is no need for Theorem \ref{thm:general-transfer} in this case (or rather, the theorem is trivial here because $J_n$ is constant). But (also unlike $w$ and $v$), the distribution of $\tau(\sigma_n)$ in $S_n$ is not uniform:

\begin{lemma}
\label{lem:permutation-completion-dist}
    Suppose $\sigma_n\in R_n$ is uniform. Then $\tau(\sigma_n)\in S_n$ is distributed according to the probability measure
    $$
    P(\pi) = \frac{1}{|R_n|}\prod_{k=1}^n (k+1)^{b_k(\pi)},
    $$
    where $b_k(\pi)$ is the number of $k$-cycles of $\pi$.
\end{lemma}
\begin{proof}
    Take $\pi\in S_n$ and consider the number of $\sigma_n\in R_n$ with $\tau(\sigma_n) = \pi$. To obtain any such $\sigma_n$ from $\pi$, each cycle $C$ of $\pi$ can be broken to form a path (in one of $|C|$ places) or can remain a cycle. Thus there are
    $$
    \prod_{C\text{ a cycle of }\pi}(|C|+1)
    $$
    partial permutations $\sigma_n\in R_n$ with $\tau(\sigma_n) = \pi$, so $P(\pi)\propto \prod_k (k+1)^{b_k(\pi)}$.
\end{proof}

The distribution $P$ belongs to a family of generalized Ewens measures of the form
$$
\Pr(\pi_n) = \frac{1}{h_n n!}\prod_{k=1}^n \theta_k^{b_k(\pi_n)}
$$
for $(\theta_k)_{k\geq 1}$ a sequence of positive reals. Various limit theorems are available for features of random permutations chosen according to these measures due to work of Zeindler \cite{zeindler} and Maples, Nikeghbali, and Zeindler \cite{maples-nikeghbali-zeindler}, among others. 

\subsubsection{Limit theorems for features of \texorpdfstring{$\tau(\sigma_n)$}{τ(σₙ)}}
Our first application of these results is to give a limit theorem for the lengths of the $k$ longest paths of a uniform $\sigma_n\in R_n$.

Let $L_i^*(\sigma_n)$ denote the length of the $i$th longest path of $\sigma_n$. 
\begin{theorem}
\label{thm:long-paths}
For $\sigma_n\in R_n$ uniform
\begin{equation}
\parens{\frac{L_i^*(\sigma_n) - \frac{1}{2}\sqrt{n}\log n}{\sqrt{n}}}_{i=1}^k\Rightarrow \parens{-\log\parens{\sum_{j=1}^i E_j}}_{i=1}^k
\end{equation}
for each fixed $k$, where the $E_j$ are i.i.d. $\mathrm{Exp}_1$ random variables.
\end{theorem}
\begin{proof}
    Let $\ell_i(\sigma_n)$ denote the $i$th longest component (i.e., path or cycle) of $\sigma_n$ for $\sigma_n\in R_n$ uniform. By definition of $\tau(\sigma_n)$, we have $\ell_i(\sigma_n) = L_i(\pi_n)$, where $L_i(\pi_n)$ denotes the $i$th longest cycle of $\pi_n\in S_n$, and where $\pi_n = \tau(\sigma_n)$ is distributed according to $P$.

    By a special case of a theorem of Zeindler \cite[Theorem 1.2]{zeindler},
    $$
    \frac{1}{n^*}\parens{L_i(\pi_n) - n^*\log n^*}_{i=1}^k \Rightarrow \parens{-\log \parens{\sum_{j=1}^i E_j}}_{i=1}^k
    $$
    where the $E_j$ are i.i.d. $\mathrm{Exp}_1$ random variables and where $n^*$ is the unique solution to
    $$
    \sum_{k=1}^\infty (k+1)e^{-k/n^*} = n.
    $$
    In our setting, it is not hard to see that 
    $$
    n^* = \frac{-1}{\log\parens{1 - (n+1)^{-1/2}}} = \sqrt{n} - \frac{1}{2} + O(n^{-1/2}),
    $$
    so a simple renormalization calculation yields
    \begin{equation}
    \label{eqn:zeindlercycle}
    \parens{\frac{\ell_i(\sigma_n) - \frac{1}{2}\sqrt{n}\log n}{\sqrt{n}}}_{i=1}^k\Rightarrow \parens{-\log\parens{\sum_{j=1}^iE_j}}_{i=1}^k
    \end{equation}
    for $\sigma_n\in R_n$ uniform.

    All that remains is to relate $\ell_i(\sigma_n)$ to $L_i^*(\sigma_n)$. By the argument from Lemma \ref{lem:permutation-completion-dist}, for each $\pi_n\in S_n$, there are 
    $\prod_{C\text{ a cycle of }\pi_n}(|C|+1)$ elements $\sigma_n\in R_n$ with $\tau(\sigma_n) = \pi_n$, and for each cycle $C$ of $\pi_n$, the proportion of these $\sigma_n$ where $C$ remains a cycle is $1/(|C|+1)$. Thus if $\sigma_n\in R_n$ is uniform and $\pi_n\in S_n$ is a fixed permutation with at least $k$ cycles, then the probability that at least one of the $k$ longest components of $\sigma_n$ is a cycle, conditional on $\tau(\sigma_n) = \pi_n$, is at most
    $$
    \sum_{j=1}^k \frac{1}{\ell_j(\pi_n) + 1} \leq \frac{k}{\ell_k(\pi_n) + 1}.
    $$
    Now let $E_n$ denote the event that a uniform $\sigma_n\in R_n$ has fewer than $k$ components or that one of the $k$ longest components of $\sigma_n$ is a cycle. Then
    $$
    \Pr(E_n)\leq \Pr(\ell_k(\sigma_n) < M) + \frac{k}{M+1}
    $$
    for each positive integer $M$: either $\ell_k(\sigma_n) < M$ (including the case where $\sigma_n$ has fewer than $k$ components), or else $\tau(\sigma_n)$ has at least $k$ cycles and the preceding conditional bound applies. Now, $\ell_k(\sigma_n)\to\infty$ in probability by (\ref{eqn:zeindlercycle}), so the first summand goes to $0$ as $n\to\infty$ for each $M$. Taking $M$ arbitrarily large thus yields $\Pr(E_n)\to 0$ as $n\to\infty$, which is to say, $(L_i^*(\sigma_n))_{i=1}^k = (\ell_i(\sigma_n))_{i=1}^k$ with probability tending to $1$.
\end{proof}

\begin{figure}
    \centering
    \includegraphics[width=1\linewidth]{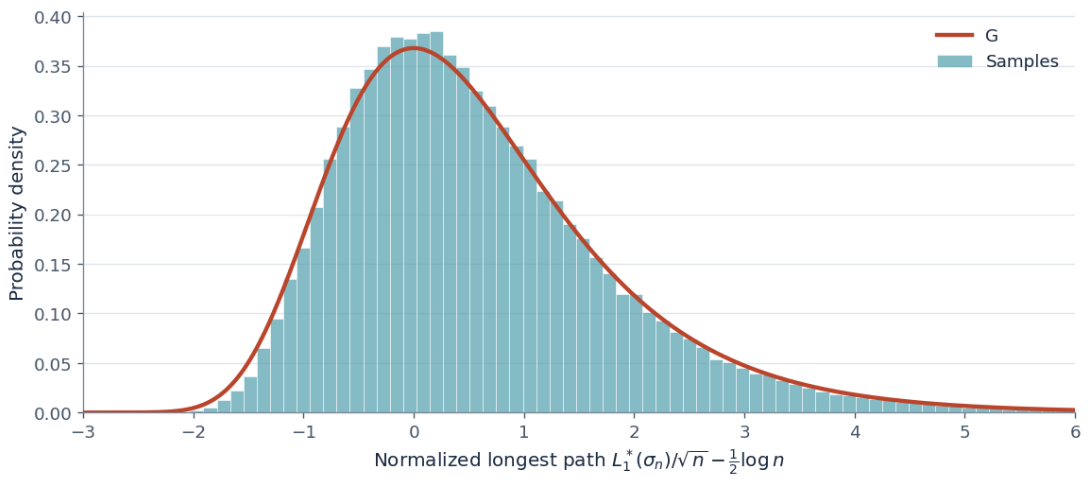}
    \caption{Normalized length of the longest path of 100,000 uniformly sampled elements of $R_{50000}$ (blue) vs. standard Gumbel limit distribution (red)}
    \label{fig:paths}
\end{figure}

In particular, this says that 
$$
\frac{L_1^*(\sigma_n) - \frac{1}{2}\sqrt{n}\log n}{\sqrt{n}}\Rightarrow G,
$$
where $G$ is standard Gumbel. This convergence is illustrated in Figure \ref{fig:paths}.

A result of Maples, Nikeghbali, and Zeindler \cite{maples-nikeghbali-zeindler} on a related distribution also provides an alternative proof of the limit theorem for the rank of a uniformly random element of $R_n$ (Theorem \ref{thm:rank-berry-esseen}).

\begin{theorem}
\label{thm:rank-zeindler}
    For $\sigma_n\in R_n$ uniform, the rank $|\sigma_n|$ (or, equivalently, $n-P(\sigma_n)$ where $P(\sigma_n)$ is the number of paths of $\sigma_n$) satisfies
    $$
    \frac{|\sigma_n| - (n - \sqrt{n})}{n^{1/4}/\sqrt{2}}\Rightarrow N(0,1).
    $$
\end{theorem}
\begin{proof}
    For $\sigma_n\in R_n$, let $p(\sigma_n)$ denote the path part of $\sigma_n$, i.e., the product of only the path components, and let $M(\sigma_n)$ denote its size, so $N(\sigma_n) + M(\sigma_n) = n$. As with the permutation part $w(\sigma_n)$, assume $p(\sigma_n)$ is standardized. Note that the number of cycles of $\tau(p(\sigma_n))$ is the number $P(\sigma_n)$ of paths of $\sigma_n$, which in turn is equal to $n-|\sigma_n|$. 

    Suppose now $\sigma_n\in R_n$ is uniform. It is easy to see that conditional on $M(\sigma_n) = k$, the distribution of $p(\sigma_n)$ is uniform on the set of elements of $R_{k}$ consisting entirely of paths. Therefore, by the same reasoning as in the proof of Lemma \ref{lem:permutation-completion-dist}, the distribution of $\tau(p(\sigma_n))$, conditional on $M(\sigma_n) = k$, satisfies
    \begin{equation}
    \label{eqn:conditional-path}
    \Pr(\tau(p(\sigma_n)) = \pi\mid M(\sigma_n) = k) \propto \prod_{C\text{ a cycle of }\pi} |C|.
    \end{equation}
    Indeed, $p(\sigma_n)$ is a uniform element of $R_k$ consisting entirely of paths. Each such element of $R_k$ arises from a permutation $\pi\in S_k$ by breaking each cycle $C$ of $\pi$ at a uniformly random point (i.e., uniformly in one of the $|C|$ possible ways). Therefore each $\pi\in S_k$ arises as $\tau(p(\sigma_n))$ for $\prod_C |C|$ distinct partial permutations $p(\sigma_n)$. 

    Let $Q(\pi) \propto \prod_C |C|$ be the resulting probability measure on $S_k$. Maples, Nikeghbali, and Zeindler \cite[Corollary 3.3]{maples-nikeghbali-zeindler} show that the number of cycles $C(\pi_k)$ of $\pi_k\in S_k$ chosen according to $Q$ satisfies 
    $$
    \frac{C(\pi_k) - \sqrt{k}}{k^{1/4}/\sqrt{2}}\Rightarrow N(0,1).
    $$

    Now apply Theorem \ref{thm:general-transfer}. Here $Z_n = P(\sigma_n)$, $J_n = M(\sigma_n)$, and $Y_k = C(\pi_k)$ with $\pi_k$ chosen according to $Q$. With $\mu_n = \sqrt{n}$ and $v_n = n^{1/4}/\sqrt{2}$, the limit theorem above gives $X_n\Rightarrow X$ for $X\sim N(0,1)$. In light of Theorem \ref{thm:permutation-size-limit} and the relation $M(\sigma_n) = n - N(\sigma_n)$, we take $c_n = \sqrt{n}$ and $d_n = n^{1/4}/\sqrt{2}$, so
    $$
    U_n = \frac{M(\sigma_n)^{1/4}/\sqrt{2}}{n^{1/4}/\sqrt{2}}\to 1
    $$
    in probability and 
    $$
    V_n = \frac{\sqrt{M(\sigma_n)} - \sqrt{n}}{n^{1/4}/\sqrt{2}}\to 0
    $$
    in probability. Thus Theorem \ref{thm:general-transfer} yields 
    $$
    \frac{P(\sigma_n) - \sqrt{n}}{n^{1/4}/\sqrt{2}}\Rightarrow N(0,1).
    $$
    The theorem follows by recalling $P(\sigma_n) = n - |\sigma_n|$.
\end{proof}
\begin{remark}
\label{rmk:saddle}
    It is worth noting that many of the results of this section could be proven from first principles using the saddle-point method. For example, the generating functions $F_k(t) = e^{t/(1-t)}/(1-t)^{k+1}$ are Hayman-admissible (see \cite[Section VIII.5]{flajolet-sedgewick} for generalities on Hayman-admissibility, and \cite{bassino-nicaud-weil} for a proof of the admissibility of $F_k$ for $k=0,1,2$). One can express the factorial moments of random variables of interest (e.g., the number of paths of length at least $j$ in a uniform $\sigma_n\in R_n$) in terms of power series coefficients of the $F_k$ and use saddle-point asymptotics for Hayman-admissible functions and the method of moments to prove limit theorems (e.g., to recover the result of Theorem \ref{thm:long-paths}). In the case of Theorem \ref{thm:long-paths}, of course, our given proof depends on Zeindler's paper \cite{zeindler}, which in turn relies on the saddle-point method.
\end{remark}

\section{Length and its distribution}
\label{sec:length-distribution}

Thus far, we have studied $R_n$ from the perspective of partial permutations and their features. As discussed in Section \ref{sec:notation-literature}, however, $R_n$, also arises in the context of algebraic monoids as the a Renner monoid for $M_n(\F)$, which is the algebraic-monoid analogue of the Weyl group of an algebraic group. This perspective leads us to consider a different set of features of elements of $R_n$. In particular, $R_n$ may be equipped with (several) natural length functions. This section proves limit theorems for these length functions. 

Section \ref{subsec:solomon-length} defines a length function $\ell(\sigma_n)$ due to Solomon \cite{solomon-length}. Section \ref{subsec:length-fixed-rank} proves a normal limit for $\ell(\sigma)$ with $\sigma\in R_n^r$---elements of rank $r$---when $n$ and $r$ are large. Section \ref{subsec:length-random-rank} transfers these results to the case where $\sigma_n\in R_n$ is uniform (using Theorem \ref{thm:rank}). Section \ref{subsec:renner-length} discusses a different length function due to Renner \cite{renner-length}. 

\subsection{Solomon's length function}
\label{subsec:solomon-length}

In \cite{solomon-length}, Solomon defines a length function $\ell$ on $R_n$ and gives several equivalent characterizations, which we now recall.

The first characterization expresses the length function $\ell$ on $R_n$ in terms of the usual length function on $S_n$. Define a graph on $R_n^r$ with an edge from $\sigma$ to $\sigma'$ if $\sigma'=s\sigma$ or $\sigma'=\sigma s$ for some adjacent transposition $s=(i,i+1)\in S_n$, $1\leq i\leq n-1$. This is
a connected, undirected graph (indeed, $R_n^r$ is an orbit of $S_n\times S_n$ acting on both sides of $R_n$ and $\{(i,i+1)\}_{1\leq i\leq n-1}$ generates $S_n$). Let $d(\sigma,\sigma')$ be the graph distance; thus
\begin{equation}
\label{eqn:length-graph-distance}
d(\sigma,\sigma')=\min\{\ell(w)+\ell(w'): \sigma=w\sigma'w',\ w,w'\in S_n\}.
\end{equation}
(Here $\ell(w)=\inv(w)$ is the number of inversions of the permutation $w$.)

This distance induces a length function $\ell(\sigma)$ on $R_n^r$ (and so on all of $R_n$) as follows. For each $1\leq r\leq n-1$, let $v_r\in R_n^r$ be the $n\times n$ nilpotent matrix
$$
\begin{pmatrix}
    0 & I_{r} \\
    0 & 0
\end{pmatrix},
$$
and let $v_0$ be the zero matrix and $v_n = I_n$.
Define $\ell(\sigma)=d(v_r,\sigma)$ for $\sigma\in R_n^r$. Thus, for example, each $v_r$ is an element of $R_n$ of length $0$. 

The definition (\ref{eqn:length-graph-distance}) is difficult to compute directly because it is not clear at first glance how to find the ```most efficient" factorization of a given $\sigma\in R_n^r$ in the form $wv_rw'$. Solomon \cite[Section 2]{solomon-length} derives a more combinatorial definition as well.

This equivalent characterization of $\ell$ is easiest to state using the diagram representation of $\sigma\in R_n^r$. For a concrete example, take $\sigma\in R_{9}^5$ to be given by the following diagram:
\begin{center}
\begin{tikzpicture}[x=0.7cm,y=0.85cm]
    \foreach \i in {1,...,9} {
        \node (top\i) at (\i,1) {$\i$};
        \node (bottom\i) at (\i,0) {$\i$};
    }
    \draw (top1.south) -- (bottom4.north);
    \draw (top3.south) -- (bottom1.north);
    \draw (top5.south) -- (bottom6.north);
    \draw (top6.south) -- (bottom5.north);
    \draw (top9.south) -- (bottom8.north);
\end{tikzpicture}
\end{center}
The length depends on three quantities that can be read off the diagram. The first is the number of crossings $\mathrm{inv}(\sigma)$, equal to the number of inversions of $\sigma$ (so $\inv(\sigma)=2$ in the example), which we have encountered before. The second and third, which we denote $A(\sigma)$ and $B(\sigma)$, respectively, are defined as follows. Consider the entries in the top row that are
in the domain $I(\sigma)$ of $\sigma$, and let $A(\sigma)$ be the minimum number of adjacent transpositions required to bring all these points to the left (so $A(\sigma)=1+2+2+4=9$ in the example). Likewise, let $B(\sigma)$ be the minimum number of adjacent transpositions required to bring the entries in the bottom row that lie in the range $J(\sigma)$ of $\sigma$ to the right (so $B(\sigma)=1+2+2+2+4 = 11$ in the example). Solomon \cite[Proposition 2.43]{solomon-length} shows 

\begin{theorem}
\label{thm:length-combinatorial}
For $\sigma_n\in R_n^r$,
$$
\ell(\sigma_n)=A(\sigma_n)+B(\sigma_n)+\inv(\sigma_n).
$$
\end{theorem}
Using this, Solomon gives a generating function for $\ell$ \cite[Theorem 2.45]{solomon-length}.
\begin{theorem}
\label{thm:length-generating-function}
With definitions above,
$$
\sum_{\sigma_n\in R_n^r}q^{\ell(\sigma_n)}=[r]!\binomq{n}{r}^2,
$$
with $[n]!=(1+q)(1+q+q^2)\dots(1+q+\dots+q^{n-1})$ the usual $q$-factorial and
$$
\binomq{n}{r}=\frac{[n]!}{[r]![n-r]!}.
$$
\end{theorem}

The results of the previous section describe the distribution of $\inv(\sigma_n)$. To determine the distribution of $A(\sigma_n)$ and $B(\sigma_n)$, we interpret the generating function of Theorem \ref{thm:length-generating-function} probabilistically. In the following, for discrete random variables $W,Z$, write $W\overset{d}{=}Z$ if $\Pr\{W=a\}=\Pr\{Z=a\}$ for all $a$.

\begin{theorem}
\label{thm:length-independent-sum}
For $\sigma_n\in R_n^r$ uniform, 
$$
\ell(\sigma_n)\overset{d}{=}X_{n,r}+Y_{n,r}+Z_r
$$
where $X_{n,r},Y_{n,r}$, and $Z_r$ are independent random variables with the following distributions:
$$
Z_r\overset{d}{=}U_1+\dots+U_r
$$
for $(U_i)_{i=1}^r$ independent with $U_i$ uniform on $\{0,1,2,\dots,i-1\}$, $1\leq i\leq r$; meanwhile $X_{n,r}$ and $Y_{n,r}$ have the same distribution, distributed as
$$
X_{n,r}\overset{d}{=}Y_{n,r}\overset{d}{=}V_{n,1}+\dots+V_{n,r}-\binom{r}{2}
=V_{n,1}+(V_{n,2}-1)+\dots+(V_{n,r}-(r-1)),
$$
{\emergencystretch=2em
where $(V_{n,i})_{i=1}^r$ are the results of a uniform sample without replacement from the set $\{0,1,\dots,n-1\}$ (so $(V_{n,i})_{i=1}^r$ are exchangeable).\par}
\end{theorem}
\begin{proof}
Divide both sides of the generating function of Theorem \ref{thm:length-generating-function} by $|R_n^r|=r!\binom{n}{r}^2$ to get 
$$
\E(q^{\ell(\sigma)})=\frac{[r]!}{r!}\frac{\binomq{n}{r}^2}{\binom{n}{r}^2},
$$
where the expectation is taken over $R_n^r$.
Each of the three terms on the right hand side has a simple interpretation. The first factor
$$
\frac{[r]!}{r!}=\frac{(1+q)(1+q+q^2)\dots(1+q+\dots+q^{r-1})}{2\cdot3\cdots r}
$$
is the generating function for $\sum_i U_i$. This is also well known as the generating function of the number of inversions of a random permutation in $S_r$—see \cite[pg. 256]{feller_vol1} or \cite[pg. 117]{diaconis-book}—reflecting the fact that, for $\sigma_n\in R_n^r$ uniform, $Z_{r} = \inv(\sigma_n) = \inv(v(\sigma_n))$ and $v(\sigma_n)$ is uniform on $S_r$ (see Lemma \ref{lem:permutation-map-conditional-uniform}).

Consider next $\binomq{n}{r}/\binom{n}{r}$. Macdonald \cite[pg. 26-7]{macdonald} gives an identity due to Euler which says
$$
e_r(1,q,q^2,\dots,q^{n-1})=q^{r(r-1)/2}\binomq{n}{r},
$$
where the $e_r$ are the elementary symmetric functions.
Divide both sides by $\binom{n}{r}q^{\binom{r}{2}}$ to get
$$
\frac{q^{-\binom{r}{2}}e_r}{\binom{n}{r}}=\frac{\binomq{n}{r}}{\binom{n}{r}}.
$$
The left side is the generating function of $V_{n,1}+\dots+V_{n,r}-\binom{r}{2}$.
\end{proof}

Theorem \ref{thm:length-independent-sum} is essentially the observation that choosing a uniform $\sigma_n\in R_n^r$ is equivalent to independently choosing two uniform $r$-subsets of $\{1,2,\dots,n\}$ and a uniform permutation from $S_r$. The choice of permutation determines $\inv(\sigma_n)$, and the choices of $r$-subsets determine $A(\sigma_n)$ and $B(\sigma_n)$. In fact, Solomon's proof of Theorem \ref{thm:length-generating-function} follows from combining this observation with the combinatorial characterization of $\ell(\sigma_n)$ of Theorem \ref{thm:length-combinatorial} and the arguments from the proof of Theorem \ref{thm:length-independent-sum}.

\subsection{Central limit theorem for \texorpdfstring{$\ell(\sigma_n)$}{ℓ(σₙ)} with deterministic rank}
\label{subsec:length-fixed-rank}

The three random variables $X_{n,r},Y_{n,r},Z_r$ of Theorem \ref{thm:length-independent-sum} are independent and each satisfies a classical central limit theorem. We first work out the means and variances (and record the central limit behavior for each). We observed earlier that $Z_r$ is the number of inversions of a uniform element of $S_r$, so its behavior is classical:
\begin{proposition}
\label{prop:crossings-fixed-rank}
For each $r$, the random variable $Z_r$ in Theorem \ref{thm:length-independent-sum} satisfies
\begin{equation}
\label{eqn:crossings-fixed-rank-moments}
\mu_{r}=\E(Z_r)=\frac{r(r-1)}{4},\qquad v^2_{r} = 
\Var(Z_r)=\frac{r(r-1)(2r+5)}{72}.
\end{equation}
As $r$ tends to $\infty$,
$$
\frac{Z_r-\mu_{r}}{v_{r}}\Rightarrow N(0,1).
$$
\end{proposition}
\begin{proof}
See \cite[pg. 117]{diaconis-book} for extensive development and references.
\end{proof}
As for $X_{n,r}$ and $Y_{n,r}$, some more calculation is in order.
\begin{proposition}
\label{prop:sampling-fixed-rank}
For $0\leq r\leq n$, for $X_{n,r}$ as in Theorem \ref{thm:length-independent-sum},
\begin{equation}
\label{eqn:sampling-fixed-rank-moments}
\mu'_{{n,r}}=\E(X_{n,r})=\frac{r}{2}(n-r),\qquad v_{{n,r}}'^2=
\Var(X_{n,r})=\frac{r(n+1)}{12}(n-r).
\end{equation}
If $(r_n)_{n\geq 1}$ is a sequence such that $r_n,n-r_n\to\infty$, then
$$
\frac{X_{n,r_n}-\mu'_{{n,r_n}}}{v_{{n,r_n}}'}\Rightarrow N(0,1).
$$
\end{proposition}
\begin{proof}
With notation as in Theorem \ref{thm:length-independent-sum}, let $\Sigma_{n,r}=(V_{n,1}+\dots+V_{n,r})$. Since the $V_{n,i}$ are exchangeable,
$$
\E(\Sigma_{n,r})=r\E(V_{n,1})=\frac{r}{n}\sum_{i=0}^{n-1}i=\frac{r(n-1)}{2}.
$$
This yields $\mu'_{{n,r}}=\E(\Sigma_{n,r})-\binom{r}{2}=\frac{r}{2}(n-r)$. Consider next
$$
\E(\Sigma_{n,r}^2)=r\E(V_{n,1}^2)+r(r-1)\E(V_{n,1}V_{n,2}).
$$
We compute
$$
\E(V_{n,1}^2)=\frac{1}{n}\sum_{i=0}^{n-1}i^2=\frac{(n-1)(2n-1)}{6}
$$
and
$$
\begin{aligned}
\E(V_{n,1}V_{n,2})
&=\frac{1}{n(n-1)}\sum_{i\ne j}ij
=\frac{1}{n(n-1)}\left[\sum_{i,j}ij-\sum i^2\right]\\
&=\frac{1}{n(n-1)}\left[\parens{\frac{n(n-1)}{2}}^2-\frac{n(n-1)(2n-1)}{6}\right]\\
&=\parens{\frac{1}{2}\binom{n}{2}-\frac{2n-1}{3}}
=\frac{1}{12}(3n-1)(n-2).
\end{aligned}
$$
Thus
$$
\E(\Sigma_{n,r}^2)=\frac{r(n-1)(2n-1)}{6}+\frac{r(r-1)}{12}(3n-1)(n-2).
$$
Finally,
$$
\Var(\Sigma_{n,r})=\E(\Sigma_{n,r}^2)-\E(\Sigma_{n,r})^2=\frac{r(n+1)}{12}(n-r)
$$
after routine simplification. This gives $v'_{{n,r}}$.

To establish the standard normal limit, we use a non-asymptotic bound due to Höglund \cite{hoglund}, which in this setting gives
$$
\sup_{x\in\R}\left|\Pr\left\{\frac{X_{n,r} - \mu'_{{n,r}}}{v'_{{n,r}}\sqrt{(n-1)/n}} \leq x \right\} - \int_{-\infty}^x \frac{e^{-t^2 / 2}}{\sqrt{2\pi}}\,dt \right| \leq C\sqrt{\frac{1}{r} + \frac{1}{n-r}}
$$
for all $n\geq 2$ and $0<r< n$, with $C$ some absolute constant. Since $\sqrt{(n-1)/n}\to 1$, it follows by the above bound and Slutsky's theorem that 
$$
\frac{X_{n,r_n} - \mu'_{{n,r_n}}}{v'_{{n,r_n}}}\Rightarrow N(0,1)
$$
provided $r_n,n-r_n\to\infty$.
\end{proof}

Putting these pieces together gives a central limit theorem for $\ell(\sigma_n)$; for $r$ fixed but growing with $n$.

\begin{theorem}
\label{thm:length-fixed-rank-normal}
With notation as in (\ref{eqn:crossings-fixed-rank-moments}) and (\ref{eqn:sampling-fixed-rank-moments}), let $\sigma_n$ be uniformly chosen in $R_n^r$. Then
$$
\E(\ell(\sigma_n))=\mu_{r}+2\mu'_{{n,r}},\qquad
\Var(\ell(\sigma_n))=v_{r}^2+2v_{{n,r}}'^2,
$$
and if $(r_n)_{n\geq 1}$ is a sequence of non-negative integers with $0\leq r_n\leq n$, $r_n\to\infty$, and such that either $n-r_n$ is bounded or goes to $\infty$, then
$$
\frac{\ell(\sigma_n)-\E(\ell(\sigma_n))}{\sqrt{\Var (\ell(\sigma_n))}}\Rightarrow N(0,1).
$$
\end{theorem}
\begin{proof}
The mean and variance are immediate from Theorem \ref{thm:length-independent-sum} and the previous calculations. For $\sigma_n\in R_n^r$ uniform, write $\E(\ell(\sigma_n)) = \mu''_{{n,r}}$ and $\Var(\ell(\sigma_n))=v_{{n,r}}''^2$, so
\begin{equation}
\label{eqn:length-limit-decomp}
\frac{\ell(\sigma_n)-\mu''_{{n,r}}}{v''_{{n,r}}}
\overset{d}{=}\frac{X_{n,r}-\mu'_{{n,r}}}{v'_{{n,r}}}\frac{v'_{{n,r}}}{v''_{{n,r}}}
+\frac{Y_{n,r}-\mu'_{{n,r}}}{v'_{{n,r}}}\frac{v'_{{n,r}}}{v''_{{n,r}}}
+\frac{Z_r-\mu_{r}}{v_{r}}\frac{v_{r}}{v''_{{n,r}}}.
\end{equation}
If $n-r_n\to\infty$, then using Propositions \ref{prop:crossings-fixed-rank} and \ref{prop:sampling-fixed-rank},
$$
\frac{X_{n,r}-\mu'_{{n,r}}}{v'_{{n,r}}},\frac{Y_{n,r}-\mu'_{{n,r}}}{v'_{{n,r}}},\quad\frac{Z_r-\mu_{r}}{v_{r}}
$$
are independent and converge to standard normals. Since
$$
\parens{\frac{v
v'_{{n,r}}}{v''_{{n,r}}}}^2+\parens{\frac{v'_{{n,r}}}{v''_{{n,r}}}}^2+\parens{\frac{v_{r}}{v''_{{n,r}}}}^2=1,$$
the claimed limit follows. On the other hand, if $n-r_n$ is bounded, then the first two ratios above go to $0$ and the third goes to $1$, so the first two terms of (\ref{eqn:length-limit-decomp}) tend to zero in probability and $(Z_r-\mu_{r})/v_{r}$ has a standard normal limit by Proposition \ref{prop:crossings-fixed-rank}. 
\end{proof}

\begin{remark}
\begin{enumerate}
\item The condition $r_n\to\infty$ is needed for a normal limit. Indeed, if $r_n=1$, then $\ell(\sigma_n)\overset{D}{=}U_1+U_2$ with $U_1,U_2$ independent and uniform on $\{0,1,\dots,n-1\}$, a decidedly non-normal random variable.
\item Both Propositions \ref{prop:crossings-fixed-rank} and \ref{prop:sampling-fixed-rank} come with non-asymptotic Berry--Esseen type error bounds and such could be fashioned for Theorem \ref{thm:length-independent-sum}.
\end{enumerate}
\end{remark}

\subsection{Central limit theorem for \texorpdfstring{$\ell(\sigma_n)$}{ℓ(σₙ)} for \texorpdfstring{$\sigma_n\in R_n$}{σₙ ∈ Rₙ} uniform}
\label{subsec:length-random-rank}

We may now combine the previous limit theorem with Theorem \ref{thm:rank} (characterizing the distribution of the rank) to determine the limiting distribution of $\ell(\sigma_n)$ for $\sigma_n$ uniform in $R_n$. 

\begin{theorem}
\label{thm:length-random-rank-normal}
For $\sigma_n$ uniform in $R_n$, the length $\ell(\sigma_n)$ satisfies
\begin{equation}
\label{eqn:length-random-rank-limit}
\frac{\ell(\sigma_n)-n^2/4}{n^{3/2}/6}\Rightarrow N(3,1).
\end{equation}
\end{theorem}
\begin{proof}
Suppose $\sigma_n\in R_n$ is uniform, and let $|\sigma_n|$ denote the rank of $\sigma_n$. Then Theorem \ref{thm:length-fixed-rank-normal} implies that
$$
\frac{\ell(\sigma_n) - \mu''_{{n,|\sigma_n|}}}{v''_{{n,|\sigma|}}} \Rightarrow N(0,1).
$$
Indeed, if $\Phi$ is the cumulative distribution function of the standard normal and $F_{n,r}$ is the cumulative distribution function of $(\ell(\sigma_n) - \mu''_{{n,r}})/v''_{{n,r}}$, then the previous theorem implies
$$
\sup_{n/2\leq r\leq n} |F_{n,r}(x) - \Phi(x)| \to 0
$$
for each $x$; otherwise we could pick a sequence $(r_n)_{n\geq 1}$ with $r_n,n-r_n\to\infty$ or $r_n\to\infty$ and $n-r_n$ bounded, violating the conclusion of Theorem \ref{thm:length-fixed-rank-normal}. Hence
\begin{align*}
    \left| \Pr\left\{ \frac{\ell(\sigma_n) - \mu''_{{n,|\sigma_n|}}}{v''_{{n,|\sigma_n|}}} \leq x \right\} - \Phi(x)\right| &\leq  \sup_{n/2\leq r\leq n} |F_{n,r}(x) - \Phi(x)|  + \Pr(|\sigma_n| < n/2) \\
    &\to 0.
\end{align*}

For the normalization and scaling, write
\begin{align*}
    \frac{\ell(\sigma_n)- n^2/4}{n^{3/2}/6} &= \frac{v''_{{n,|\sigma_n|}}}{n^{3/2}/6} \frac{\ell(\sigma_n) - \mu''_{{n,|\sigma_n|}}}{v''_{{n,|\sigma_n|}}}  + \frac{\mu''_{{n,|\sigma_n|}}- n^2/4}{n^{3/2}/6}.
\end{align*}
Combining Propositions \ref{prop:crossings-fixed-rank} and \ref{prop:sampling-fixed-rank} with Theorem \ref{thm:rank-berry-esseen} gives
$$
\mu''_{{n,|\sigma_n|}} = \frac{n^2}{4} + \frac{n^{3/2}}{2} + o_p(n^{3/2})
$$
and
$$
v_{{n,|\sigma_n|}}''^2= \frac{n^3}{36} + O_p(n^{5/2}).
$$
Therefore
$$
\frac{\mu''_{{n,|\sigma_n|}}- n^2/4}{n^{3/2}/6} = 3 + o_p(1) \quad\text{and}\quad \frac{v''_{{n,|\sigma_n|}}}{n^{3/2}/6} = 1 + o_p(1).
$$
The theorem now follows from Theorem \ref{thm:length-fixed-rank-normal} and Slutsky's theorem.
\end{proof}

\subsection{Renner's length function}
\label{subsec:renner-length}
Renner \cite{renner-length} defines a different but closely related length function on $R_n$, which we denote $\ell_R$, by 
$$
\ell_R(\sigma) = \dim B\sigma B,
$$
where $B$ is the usual Borel subgroup of $\mathrm{GL}_n$ consisting of nonsingular upper-triangular matrices, and the dimension is in the sense of the dimension of an algebraic variety. The limit theorem for $\ell$ implies a limit theorem for $\ell_R$ thanks to a well-known relationship between $\ell$ and $\ell_R$ \cite[Eq. (121)]{solomon-reductivemonoids}. In the interest of accessibility, we first restate this relation combinatorially:

\begin{lemma}
\label{lem:renner-solomon-relation}
    Let $\ell$ denote Solomon's length function and $\ell_R$ denote Renner's length function on $R_n$. Then
    $$
    \ell_R(\sigma_n) = \ell(\sigma_n) + \binom{|\sigma_n|+1}{2}.
    $$
\end{lemma}
\begin{proof}
Can and Renner \cite{can-renner} show that $\ell_R(\sigma_n)$ may be computed combinatorially via the formula
$$
\ell_R(\sigma_n) = \sum_{i\in I(\sigma_n)} (i + n - \sigma_n(i))  - \mathrm{coinv}(\sigma_n),
$$
where 
$$
\mathrm{coinv}(\sigma_n) = \#\{(i,j) : i<j,0<\sigma_n(i)<\sigma_n(j)\}.
$$

Let $A(\sigma_n), B(\sigma_n)$, and $\inv(\sigma_n)$ be the quantities appearing in the characterization of Solomon's length function in Theorem \ref{thm:length-combinatorial}. Clearly
$$
\mathrm{coinv}(\sigma_n) = \binom{|\sigma_n|}{2} - \inv(\sigma_n),
$$
because every pair $(i,j)$ with $i,j\in I(\sigma_n)$ (i.e., with both $\sigma_n(i)$ and $\sigma_n(j)$ defined/nonzero) either gives rise to a crossing when $\sigma_n$ is drawn in diagram notation or gives rise to a coinversion pair. It is not hard to see from the definition of $A(\sigma_n)$ that
$$
A(\sigma_n) = \sum_{i\in I(\sigma_n)} i -\sum_{i=1}^{|\sigma_n|}i = \sum_{i\in I(\sigma_n)} i - \binom{|\sigma_n|+1}{2}.
$$
Similarly,
$$
B(\sigma_n) = \sum_{i\in I(\sigma_n)}(n - \sigma_n(i) + 1) - \binom{|\sigma_n| + 1}{2}.
$$
Thus
$$
\sum_{i\in I(\sigma_n)} i = A(\sigma_n) + \binom{|\sigma_n|+1}{2} \quad\text{and}\quad \sum_{i\in I(\sigma)} n - \sigma_n(i) = B(\sigma) + \binom{|\sigma|}{2},
$$
so
\begin{align*}
    \ell_R(\sigma_n) &= \sum_{i\in I(\sigma_n)} (i+n - \sigma_n(i)) - \mathrm{coinv}(\sigma_n) \\
    &= A(\sigma_n) + \binom{|\sigma_n|+1}{2} + B(\sigma_n) + \binom{|\sigma_n|}{2} + \inv(\sigma_n) - \binom{|\sigma_n|}{2} \\
    &= \ell(\sigma_n) + \binom{|\sigma_n|+1}{2},
\end{align*}
as claimed.
\end{proof}

\begin{theorem}
    For $\sigma_n$ uniform in $R_n$, Renner's length function $\ell_R(\sigma_n)$ satisfies
    $$
    \frac{\ell_R(\sigma_n) - 3n^2 / 4}{n^{3/2}/6}\Rightarrow N(-3,1).
    $$
\end{theorem}
\begin{proof}
By Theorem \ref{thm:rank-berry-esseen}, we have $|\sigma_n| = n - \sqrt{n} + O_p(n^{1/4})$ and $|\sigma_n|^2 = n^2 - 2n^{3/2} + O_p(n^{5/4})$, so
$$
\binom{|\sigma_n| + 1}{2} = \frac{n^2}{2} - n^{3/2} + o_p(n^{3/2}).
$$
Thus
\begin{align*}
\frac{\ell_R(\sigma_n) - 3n^2/4}{n^{3/2}/6} &= \frac{\ell(\sigma_n) - n^2/4}{n^{3/2}/6} + \frac{\binom{|\sigma_n|+1}{2} - n^2/2}{n^{3/2}/6} \\
&= \frac{\ell(\sigma_n) - n^2/4}{n^{3/2}/6}  - 6 + o_p(1).
\end{align*}
The claim therefore follows from Theorem \ref{thm:length-random-rank-normal}.
\end{proof}

\begin{remark}
    A different approach to understanding the central limit theorem for $\ell_R(\sigma_n)$ follows from an elegant generating function due to Can and Renner \cite{can-renner-hpoly}, who show
    \begin{equation}
        \sum_{\sigma_n\in R_n}q^{\ell_R(\sigma_n)} = \sum_{k=0}^n \binomq{n}{k}^2 [k]! q^{\binom{k+1}{2}} = q^{\binom{n+1}{2}}[n]! W_n\parens{-\frac{1-q}{q};q},
    \end{equation}
    where $W_n$ denotes a little $q$-Laguerre (Wall) polynomial. Each summand $\binomq{n}{k}^2[k]! q^{\binom{k+1}{2}}$ in the second sum above corresponds to the sum $\sum_{\sigma_n\in R_n^k} q^{\ell_R(\sigma_n)}$, i.e., the contribution of $R_n^k$ to the generating function. Interpreting each factor of $\binomq{n}{k}^2[k]!q^{\binom{k+1}{2}}$ as a generating function therefore leads to a generating-function proof of Lemma \ref{lem:renner-solomon-relation} (mirroring the proof of Theorems \ref{thm:length-combinatorial} and \ref{thm:length-independent-sum}). 
\end{remark}

\printbibliography

\end{document}